\documentclass[12pt]{amsart}
\usepackage{amsfonts}
\usepackage{amsmath}
\usepackage{amssymb}
\usepackage[margin=1.2in]{geometry}
\usepackage{verbatim}
\usepackage{xcolor}
\usepackage{tcolorbox}

\usepackage{accents}

\newtheorem{theorem}{Theorem}[section]

\newtheorem{lemma}{Lemma}[section]
\newtheorem{definition}{Definition}[section]
\theoremstyle{remark}
\newtheorem{remark}{Remark}[section]

\DeclareMathOperator{\Cont}{C}

\DeclareMathOperator{\di}{d\hspace{-1.5pt}}

\newcommand {\CC } {\mathbb{C}}

\newcommand {\N } {\mathcal{N}}
\newcommand {\M } {\mathcal{M}}
\newcommand {\U } {\mathcal{U}}
\newcommand {\R } {\mathbb{R}}
\newcommand {\LL } {\mathcal{L}}

\usepackage{comment}
\usepackage[shortlabels]{enumitem}

\makeatletter
\@namedef{subjclassname@2020}{%
  \textup{2020} Mathematics Subject Classification}
\makeatother

\usepackage{xcolor}
\usepackage[hidelinks]{hyperref}
\hypersetup{
    colorlinks = false,
    linkcolor = red,
    anchorcolor = red,
    citecolor = green,
    filecolor = red,
    urlcolor = red,
    linktoc=page}
    
\usepackage{cleveref}

\usepackage{graphicx}
\usepackage{subfigure}
\usepackage{float}
\usepackage{caption}
\usepackage{mathrsfs}

\begin{document}

	\title[]{Null Spaces of Boundary Problems in Tempered Distributions}

\author[J.~Badardinov]{Jamil Badardinov$^\spadesuit$} 

\address[$^\spadesuit$]{Ghent Analysis \& PDE Center, Department of Mathematics: Analysis, Logic and Discrete Mathematics\\ Ghent University\\
		Krijgslaan 297\\ B 9000 Ghent\\ Belgium} 
\email{Jamil.Badardinov@UGent.be}

\email{}
	

\begin{abstract}
We study the null space of homogeneous boundary value problems for systems of constant-coefficient differential operators in a half-space, with solutions considered in the space of tempered distributions. 

Away from the set where the leading normal coefficient of the determinant vanishes, we construct a fundamental solution matrix by means of contour integrals and obtain a representation of distributional solutions in \(\,\mathscr D'\,\) of the transformed system.

Under the assumption that the characteristic polynomial admits the dichotomy of its roots across the real line and that the boundary operator satisfies the Shapiro-Lopatinskii condition, we prove that the tangential Fourier transform of every tempered solution from \(\,\mathscr S'\,\) of the homogeneous boundary problem is supported in an exceptional set determined by the zeros of the leading coefficient and by the set of coincidence of roots of the two determinant factors. Temperedness excludes the exponentially growing component, whereas the Shapiro-Lopatinskii condition eliminates the remaining component. 

In particular, if the exceptional set consists only of the origin, every solution is polynomial in the tangential variables, with coefficients that are tempered distributions in the normal variable.
\end{abstract}    
	\maketitle
	
	\tableofcontents


\section{Introduction}
\label{sec:intro}

We consider boundary value problems for systems of differential equations in the half‑space \(\, \R^n_+ = \{x = (x_1,\dots,x_n) \in \R^n \mid x_n > 0\}.\,\) 

\noindent We use the notations \(\, D_j = -i\frac{\partial}{\partial x_j}\quad (j=1,\dots,n),\qquad D_x = (D_1,\dots,D_n).\,\)

Let \(\,\mathcal{L}(D_x)\,\) be an \(\,m\times m\,\) matrix differential operator with constant coefficients (possibly complex),
and let \(\,\mathcal{B}(D_x)\,\) be a \(\,\mu\times m\,\) matrix differential operator with constant coefficients (also possibly complex).
Note that the number of boundary conditions \(\,\mu\,\) is determined by \(\,\mathcal{L},\,\) see \Cref{subsec:SL},  
and \(\,\mathcal{B}\,\) satisfies the Shapiro-Lopatinskii condition relative to \(\,\mathcal{L}.\,\)

In this work, we characterise the null space of the boundary problem
\begin{equation} \label{eq:problem}
\begin{cases}
\mathcal{L}(D_x) U = 0, & x \in \R^n_+,\\[4pt]
\mathcal{B}(D_x)U\big|_{x_n=0}=0,
\end{cases}
\end{equation}
where \(\,U=(u_1,\dots,u_m)^T\,\) is a vector‑valued function (or distribution) in \(\,\R^n_+.\,\) 

Typical scalar examples are the Laplace equation with Dirichlet or Neumann conditions,
and the heat equation with an initial condition:
\[\Delta u = 0,\quad\quad\qquad\;\, x\in\R^n_+,\qquad\;\;\qquad u|_{x_n=0}=0\;\text{ or }\;\partial_{x_n}u|_{x_n=0}=0;\;\]
\[\partial_t u - \Delta_x u = 0, \quad\; x,t\in\R^{n+1}_+,\qquad\quad u|_{t=0}=0.\qquad\qquad\qquad\qquad\quad\]
For a system of equations in the whole space \(\,\LL(D_x)U = 0,\quad x\in\R^n\,\) it is well known that if \(\,\LL\,\) is nondegenerate everywhere: \(\,\det\LL(\xi) \not= 0\; \forall \xi \in \R^n,\,\) then the system has a unique solution in \(\,\mathscr S'(\R^n),\,\) and if \(\,\LL\,\) satisfies the condition of ellipticity \(\,\det\LL(\xi) = 0 \iff \xi = 0,\,\) then any solutions in \(\,\mathscr S'(\R^n)\,\) differ by a polynomial. If we enlarge the class of solutions to \(\,\mathscr{D}'(\R^n)\,\) then the situation can be significantly different, as, for example, the vector-function \(\,U(x) = e^{i\xi x}C,\,\) where \(\,\xi \in \CC^n,\,\) \(\,C \in \CC^m\,\) is such that \(\,\LL(\xi)C = 0,\,\) is a solution of \(\,\LL(D_x)U = 0,\,\) and the growth of such a solution can be exponential.

The result of Schwartz \cite{Schwartz1997} on the first order ODE \(\,D_t u = 0\,\) says that all the solutions in \(\,\mathscr D'\,\) are only the constant function. Its generalisation to higher order ODEs says that all the solutions to an ODE \(\,L(D_t)u = 0\,\) in \(\,\mathscr D'\,\) are only the classical solutions. An elegant method of demonstrating this is to reduce the equation to the first order system \(\,ED_tw = Aw,\,\) where \(\,E\,\) is the diagonal matrix having the leading coefficient in the last place and 1 in the others, \(\,A\,\) is composed of the coefficients of \(\,L\,\) as in \eqref{pencilEquation}, \(\,w\,\) is composed of the derivatives of \(\,u,\,\) and showing that \(\,D_t(G(-t)v(t)) = 0,\,\) where \(\,G(t)\,\) is the fundamental matrix of the system, which in this case has the inverse \(\,G(-t),\,\) as the leading coefficient of \(\,L\,\) is not zero.

The same method of converting to systems of the form \(\,\mathscr ED_t\mathcal W = \mathscr A\mathcal W\,\) can be used to show the same result on systems of ODEs \(\,\LL(D_t) U = 0\,\) of arbitrary order which are not degenerate in the sense that \(\,\det \LL(\lambda) \not\equiv 0,\,\) as the determinant of the matrix \(\,\lambda \mathscr E - \mathscr A\,\) is not identical zero (it is exactly \(\,\det \LL(\lambda)\,\)), however several complications arise during the way. While in case the leading coefficient matrix is invertible the process remains unchanged, as soon as the leading coefficient matrix degenerates one has to pay attention to degeneracy of the corresponding generalised fundamental solution matrix \(\,\mathscr G\,\) and consequently to the subspace of consistent initial values generated by the solutions, and corresponding projectors \(\,\Pi\,\) onto that subspace. 

\smallskip
 
Although boundary problems in distributional classes have been studied by Pavlov, Tovmasyan, Kosheleva and others, the available uniqueness results are formulated under specific assumptions on the solution space, normal-variable growth, spectral regularity, and the boundary symbol. An early systematic treatment was given by Pavlov in \cite{Pavlov1977}, who described uniqueness classes for general scalar constant-coefficient boundary problems in a half-space. Later in \cite{Pavlov2013} he treated solvability of boundary problems for initial data in the class of tempered distributions. Subsequent works of Tovmasyan treated general boundary problems for equations and systems in classes of distributional functions \cite{Tovmasyan1984a, Tovmasyan1987}, including nonregular systems \cite{Tovmasyan1988} and problems in which the Lopatinskii condition is violated \cite{Tovmasyan1984b}. General boundary problems for first-order systems and higher-order scalar ordinary differential equations in distributional classes were studied by Kosheleva in \cite{Kosheleva1984a, Kosheleva1984b}.

In the cited works on PDEs, solutions are generally considered, after the Fourier transform in the first \(\,n-1\,\) variables, as \(\,\mathscr S'(\mathbb R^{n-1})\,\)-valued functions of the normal variable, subject to additional regularity or growth assumptions; in these works the regularity in the normal variable is imposed as part of the definition of a class of solutions rather than derived from a representation of the set of distributional solutions. 

The current work proves that for a Fourier transformed in the first \(\,n-1\,\) variables homogeneous system of PDEs all the solutions in class \(\,\mathscr D'((\R^{n-1}\setminus\N_0) \times \R_+)\,\) are eventually the distributions of the class \(\,\Cont^\infty(\overline{\R_+}, \mathscr D'(\R^{n-1}\setminus\N_0))\,\) for a specific exceptional set \(\,N_0,\,\) and for suitable operators the initial data can be chosen in order for solution to belong to \(\,\Cont^\infty(\overline{\R_+}, \mathscr S'(\R^{n-1}\setminus\N_0)),\,\) where \(\,\mathscr S'(\R^{n-1}\setminus\N_0)\,\) is the restriction of the class \(\,\mathscr S'(\R^{n-1})\,\) to the set \(\,\R^{n-1}\setminus\N_0.\,\)

The objective of the current work is to establish results on uniqueness of solutions in the class of tempered distributions to boundary problems for equations with constant coefficients that admit the decomposition of roots \(\,\lambda_j\,\) in the normal variable \(\,\xi_n\,\) of the determinant \(\,\det \LL(\xi)\,\) of the symbol of the operator \(\,\LL(\xi)\,\) into those lying in the closed upper complex half plane \(\,\lambda_j \ge 0\,\) and those lying in the open lower half plane \(\,\lambda_j \le 0.\,\) 

An example of such a class of operators is homogeneous Douglis-Nirenberg-Volevich (\cite{DouNi1955, Volevich1960}) quasi-elliptic operators for the number of variables \(\,n \ge 3\,\) or the latter class operators for \(\, n = 2\,\) with a real determinant. For complex coefficients, the case \(\,n = 2\,\) can fail to yield such a decomposition, as example \(\,\partial_{x_1} + i\partial_{x_2}\,\) shows.

The outline of this work is as follows. 
Section~\ref{sec:func_FT} introduces the class of tempered distributions \(\,\mathscr S'(\overline{\R^n_+})\,\) in which the boundary problem is considered.
Afterwards, Section~\ref{sec:main_res} provides an introduction to the Shapiro-Lopatinskii condition and states the main results on the representation of solutions to the equation and the boundary problem satisfying the Shapiro-Lopatinskii condition in the Fourier images in normal variables, along with supplementary lemmas on smoothness of coefficients of polynomials decomposed into products of ones, and on a particular case of the main result concerning tempered distributions of class \(\,\mathscr S'(\overline{\R^n_+})\,\) supported in \(\,\{0\}\times\overline{\R_+}.\,\)
Section~\ref{sec:profOfLem} contains the proof of the lemma on tempered distributions with singleton support in the tangential variables.
Section~\ref{sec:profOfThms} is devoted to proofs of the main theorems on the representation of solutions in \(\,\mathscr D'(\R^n_+)\,\) of the equation \(\,\LL(\xi',D_n) \widehat U = 0,\,\) and on the representation in \(\,\mathscr S'(\overline{\R^n_+})\,\) of solutions of the boundary problem satisfying the Shapiro-Lopatinskii condition. The \nameref{app:appendix} contains a computation of rank of a certain contour integral matrix.

\bigskip

\section{Function spaces and Fourier transform}
\label{sec:func_FT}

Denote the closed Euclidean half‑ space by \(\,\overline{\R^n_+}= \{x\in\R^n : x_n\ge 0\}.\,\)
The {Schwartz space} \(\,\mathscr S\bigl(\overline{\R^n_+}\bigr)\,\) consists of all
\(\,\Cont^\infty\,\) functions \(\,\phi\,\) on \(\,\overline{\R^n_+}\,\) such that
\[\sup_{x\in\overline{\R^n_+}} \bigl| x^\beta D^\gamma \phi(x) \bigr| < \infty
\qquad\text{for all } \,\beta,\gamma.\]

\noindent The topology on \(\,\mathscr S\bigl(\overline{\R^n_+}\bigr)\,\) is generated by the seminorms on the left‑hand side.  
Its dual \(\,\mathscr S'\bigl(\overline{\R^n_+}\bigr)\,\) is the space of {tempered distributions} on the closed half‑space.

For a tempered distribution \(\,U \in \mathscr S'\bigl(\overline{\R^n_+}\bigr)\,\) (or for a function in the Schwartz space in \(\,\overline{\R^n_+}\,\)),
we define its {partial Fourier transform} with respect to the tangential variables
\(\,x' = (x_1,\dots,x_{n-1})\,\) as follows.  
First, for a test function \(\,\phi \in \mathscr S\bigl(\overline{\R^n_+}\bigr),\,\) let
\[\hat{\phi}(\xi', x_n) = \int_{\R^{n-1}} e^{-i x'\cdot\xi'} \phi(x',x_n)\di x'.\]

\noindent Then \(\,\widehat U(\xi', x_n)\,\) is the tempered distribution characterised by
\[\bigl\langle \widehat U(\xi', x_n),\, \phi(\xi', x_n) \bigr\rangle
= \bigl\langle U(x', x_n),\, \hat{\phi}(x', x_n) \bigr\rangle
\qquad \forall\,\phi \in \mathscr S\bigl(\overline{\R^n_+}\bigr).\]

\bigskip

\section{Main results}
\label{sec:main_res}
In this work, we consider \(\,m\times m\,\) partial differential operators \(\,\LL\,\) with \(\,\det\LL \not\equiv 0.\,\) Recall that \(\,L(\xi)=\det\mathcal{L}(\xi).\,\) Let \(\,N\,\) be the degree of \(\,L(\xi',\lambda)\,\) in the variable \(\,\lambda.\,\) Then we can write the determinant polynomial as
\[L(\xi',\lambda) = \sum_{j=0}^{N} a_j(\xi')\lambda^{j}, \qquad \lambda = \xi_n.\]
If \(\,N=0,\,\) i.e. \(\,L(\xi',\lambda) = a(\xi'),\,\) then the solution \(\,U\,\) from \(\,\mathscr S'(\overline{\R^n_+})^m\,\) is a distribution of class \(\,\mathscr S'(\overline{\R^n_+})^m\,\) with \(\,\operatorname{supp} \,\, \widehat U \subseteq \{\xi':\,a(\xi') = 0\}\times\overline{\R}_+.\,\) Henceforth, we assume \(\,N > 0.\,\)

We introduce the exceptional set
\[\N_0 = \{\xi'\in\R^{n-1} : a_N(\xi') = 0\}.\]
on which the leading coefficient vanishes.

The first main theorem of the paper gives the complete structure of solutions of the Fourier‑transformed ODE system away from \(\,\N_0.\,\) 
\smallskip

\noindent In the remaining part, the object of study switches to boundary problems for operators admitting the dichotomy of roots of the determinant of its symbol across the real line, more specifically \(\,L(\xi',\lambda) = L^+(\xi',\lambda)L^-(\xi',\lambda).\,\)

\noindent We should then introduce the second exceptional set
\[\M_0 = \left\{\xi'\in \R^{n-1}\setminus\mathcal{N}_0: L^+(\xi',\cdot)\, \text{ and } \,L^-(\xi',\cdot)\, \text{ have a common root}\right\},\]
and put \(\,\U_0 = \N_0 \cup\M_0.\)

\noindent The second theorem shows that, under the Shapiro–Lopatinskii condition, the support of the Fourier transform of any tempered solution is contained in \(\,\U_0.\)

\subsection{General solution of the transformed ODE}

The following theorem describes the general solution of the homogeneous ODE system after partial Fourier transform.

\begin{theorem} \label{thm:gensol} 

Let 
\[\mathcal L(\xi',D_n) = \sum_{j=0}^{t}A_j(\xi')D_n^j, \qquad D_n=-i\partial_{x_n},\]
be an \(\,m\times m\,\) matrix differential operator, where 
\[ \Omega = \mathbb R^{n-1}\setminus\mathcal N_0, \qquad \mathcal N_0 = \{\xi'\in\mathbb R^{n-1}:a_N(\xi') = 0\}. \]
For \(\,0\leq k\leq t-1,\,\) define 
\begin{equation} \label{Hk}
H_k(\xi',\lambda) := \sum_{j=k+1}^{t} A_j(\xi')\lambda^{j-1-k},
\end{equation}
and set 
\begin{equation} \label{longH}
\mathcal H(\xi',\lambda) := \begin{pmatrix} H_0(\xi',\lambda)& H_1(\xi',\lambda)& \cdots& H_{t-1}(\xi',\lambda) \end{pmatrix}.
\end{equation}
Define for a positively oriented contour \(\,\Gamma(\xi')\,\) enclosing all roots of \(\,L(\xi',\lambda)\,\) the fundamental matrix of the system 
\[ \mathcal G(\xi',x_n) := \frac{1}{2\pi i} \int_{\Gamma(\xi')} e^{i\lambda x_n} \mathcal L(\xi',\lambda)^{-1} \mathcal H(\xi',\lambda)\,d\lambda. \]
Then \(\,\mathcal G \in \Cont^\infty(\Omega\times\mathbb R)^{m\times mt}, \,\) and every column of \(\,\mathcal G\,\) is a solution of 
\begin{equation} \label{FourierMainEquation}
     \mathcal L(\xi',D_n)\widehat U = 0.
\end{equation}
Let 
\[ \mathscr G(\xi',x_n) := \begin{pmatrix} \mathcal G(\xi',x_n)\\ D_n\mathcal G(\xi',x_n)\\ \vdots\\ D_n^{t-1}\mathcal G(\xi',x_n) \end{pmatrix}. \]
Then \(\, \Pi(\xi') := \mathscr G(\xi',0)\quad \,\) 
is the projector onto the space of admissible initial data, and 
\[ \mathscr G(\xi',x_n)\Pi(\xi') = \mathscr G(\xi',x_n). \]
Every distributional solution \(\,\widehat U\in\mathscr D'(\Omega\times\mathbb R_+)^m \,\) of \eqref{FourierMainEquation} admits a representation 
\[ \widehat U(\xi',x_n) = \mathcal G(\xi',x_n)\mathcal C(\xi'),\]
where \(\,\mathcal C\in\mathscr D'(\Omega)^{mt} \,\) satisfies \(\,\Pi \mathcal C=\mathcal C.\,\) Under this normalisation, \(\,\mathcal C\,\) is unique. 
\end{theorem}

\begin{remark} \label{remark:smooth}
This also means that all the solutions \(\,\widehat U\,\) of the equation \eqref{FourierMainEquation} in the domain \(\,(\R^{n-1}\setminus\N_0)\times \R_+\,\) can be represented as those from the space \(\,\Cont^\infty(\R_+,\; \mathscr{D}'(\R^{n-1}\setminus\N_0))^m,\,\) and the limits \(\,\lim\limits_{x_n \rightarrow +0} D_{x_n}^k\widehat U(\xi',x_n)\,\) exist in \(\,\mathscr{D}'(\R^{n-1}\setminus\N_0)^m.\,\)
\end{remark}
\bigskip

\subsection{The Shapiro-Lopatinskii condition}
\label{subsec:SL}
Now, as we proved that all the solutions in \(\,\mathscr D'(\R^n_+)\,\) of the Fourier transformed system \eqref{FourierMainEquation} are distributions of class \(\,\Cont^\infty(\R_+,\;\\ \mathscr{D}'(\R^{n-1}\setminus\N_0))^m\,\) with limits \(\,\lim\limits_{x_n \rightarrow +0} D_{x_n}^k\widehat U(\xi',x_n)\,\) existing in \(\,\mathscr{D}'(\R^{n-1}\setminus\N_0)^m,\,\) we can consider boundary problems for systems of PDEs after applying the Fourier transform in the tangential variables
\(\,x' = (x_1,\dots,x_{n-1}).\,\)

After the transform, the homogeneous boundary problem 
\begin{equation*}
\begin{cases}
\mathcal{L}(D_x)U = 0, \quad x_n>0,\\
\mathcal{B}(D_x)U\big|_{x_n=0}=0
\end{cases}
\end{equation*}
becomes a boundary problem for a system of ordinary differential equations in the normal variable \(\,x_n,\,\) parametrised by the frequency \(\,\xi'\,\):
\begin{equation} \label{FourierBoundProbl}
    \begin{cases}
        \mathcal{L}(\xi', D_{x_n}) \widehat U(\xi', x_n) = 0, \quad x_n > 0,\\
        \mathcal{B}(\xi', D_{x_n}) \widehat U(\xi', x_n)\big|_{x_n=0}=0
    \end{cases}
\end{equation}

Recall first the smoothness properties of the coefficients of a representation of a polynomial as a product of two polynomials \cite[Lemma~3.4]{AlKrMiLo1998}.

\begin{lemma} \label{lemma:smooth}
Suppose that for \(\,\xi'\in \R^{n-1}\setminus\mathcal{N}_0,\,\) the polynomial \(\,L\,\) admits a factorisation
\[L(\xi',\lambda) = L^+(\xi',\lambda)L^-(\xi',\lambda),\]
where the degrees of \(\,L^+\,\) and \(\,L^-\,\) in \(\,\lambda\,\) are constant
and equal to \(\,\mu\,\) and \(\,\nu,\,\) respectively, with \(\,\mu+\nu=N.\,\)
Write
\[L^+(\xi',\lambda) = \lambda^\mu + a_{\mu-1}^+(\xi')\lambda^{\mu-1} +\cdots+ a_0^+(\xi'),\]
\[L^-(\xi',\lambda) = a_N(\xi')\lambda^\nu + a_{\nu-1}^-(\xi')\lambda^{\nu-1} +\cdots+ a_0^-(\xi').\]
Define
\[
\M_0 = \left\{\xi'\in \R^{n-1}\setminus\mathcal{N}_0: L^+(\xi',\cdot)\, \text{ and } \,L^-(\xi',\cdot)\, \text{ have a common root}\right\}
\]
Then all the coefficients \(\, a_0^+,\ldots,a_{\mu-1}^+, \quad a_0^-,\ldots,a_{\nu-1}^-\,\) are real analytic on\\ \(\,\R^{n-1}\setminus(\N_0\cup\M_0).\,\)
\end{lemma}

Denote \(\,\U_0 := \N_0\cup\M_0.\,\)

\begin{definition}
Say that \(\,L\,\) admits the dichotomy of roots across the real line for \(\,\xi'\in \R^{n-1}\setminus\U_0\,\) if it admits a representation
\begin{equation}\label{eq:factorisatonL}
L(\xi',\lambda)=L^+(\xi',\lambda)\cdot L^-(\xi',\lambda),\qquad
L^+(\xi',\lambda)=\prod\nolimits_{j=1}^\mu (\lambda-\lambda_j^+(\xi')),
\end{equation}
for  \(\,\xi'\in \R^{n-1}\setminus\U_0,\,\) where the roots \(\,\operatorname{Im}\lambda_j^+(\xi') \ge 0\,\) for the roots \(\,\lambda_j^+\,\) of \(\,L^+,\,\) and \(\,\operatorname{Im}\lambda_j^-(\xi') < 0\,\) for the roots \(\,\lambda_j^-\,\) of \(\,L^-.\,\)
\end{definition}

\begin{remark}
The set \(\,\N_0\,\cup\,\M_0\,\) is contained in the set \(\,\N_0\,\cup\,\bigl\{\xi':\prod\limits_{1\le j < r \le k}[\rho_j(\xi')-\rho_r(\xi')] = 0\bigr\},\,\) where \(\,\rho_1(\xi'), \dots, \rho_k(\xi')\,\) are all nonidentical in \(\,\R^{n-1}\,\) roots of \(\,L(\xi',\lambda).\,\) Multiplying the expression \(\,\prod\limits_{1\le j < r \le k}\bigl(\rho_j(\xi')-\rho_r(\xi')\bigr)^2\,\) by a sufficiently large power of \(\,a_N(\xi'),\,\) we find that the last set is the set of zeros of some polynomial.

In particular, such a set
\begin{enumerate}[(i)]
    \item is closed;
    \item has zero Lebesgue measure;
    \item consequently, has empty interior.
\end{enumerate}
\end{remark}
\medskip

We impose on the pair \(\,\mathcal{B},\,\mathcal{L}\,\) the following complementing condition, which we call the Shapiro-Lopatinskii condition:

\begin{definition}
The boundary operator \(\,\mathcal{B}\,\) is said to satisfy the \textbf{Shapiro-Lopatinskii condition} relative to \(\,\mathcal{L}\,\) in the domain \(\,\R^{n-1}\setminus\U_0\,\) if for every \(\,\xi'\in\R^{n-1}\setminus\U_0\,\) the matrix
\begin{equation} \label{BoundaryMatrix}
\frac{1}{2\pi i} \int_{\Gamma_+(\xi')} \mathcal B(\xi',\lambda) \mathcal L(\xi',\lambda)^{-1} \mathcal H(\xi',\lambda)\,d\lambda
\end{equation}
has \(\,\mu\,\) rows and rank \(\,\mu,\,\) where \(\,\mu\,\) is the number of roots of \(\,L\,\) in the upper half-plane, and \(\,\Gamma_+\,\) is a contour enclosing the roots of \(\,L^+\,\) and containing no roots of \(\,L^-,\,\) and \(\,\mathcal H\,\) is the matrix defined in \eqref{longH}.
\end{definition} 

The  Shapiro-Lopatinskii  condition originates in the works
\cite{Lopatinski1953, Shapiro1953, AgDouNi1964, Solonnikov1964}. 
In Ya. B. Lopatinskii's original formulation (\cite{Lopatinski1953}) for Petrovsky elliptic systems, the condition was the full row rank of the rectangular matrix
\[
 \frac{1}{2\pi i}
 \int_{\Gamma_+(\xi')}
 \mathcal B(\xi',\lambda)\LL(\xi',\lambda)^{-1}
 \bigl(
    I_p,\lambda I_p,\ldots,\lambda^{m-1}I_p
 \bigr)\,d\lambda .
\]
But it is also worth noting that the class of matrix operators considered in his work, namely Petrovsky elliptic operators, implied that the coefficient matrix of the highest-order normal derivative is invertible., which makes the rank condition on the last matrix equivalent to the rank condition on \eqref{BoundaryMatrix}.

\medskip
For Douglis-Nirenberg elliptic systems the Shapiro-Lopatinskii condition was formulated in the following way (see \cite{AgDouNi1964, Solonnikov1964}, in the last work it was called the complementing condition): let \(\,\widetilde{\mathcal{L}}(\xi)\,\) be the adjugate matrix of \(\,\mathcal{L}(\xi),\,\) i.e.,
\begin{equation}\label{def:adjugate_matrix}
\widetilde{\mathcal{L}}(\xi)\mathcal{L}(\xi)=\mathcal{L}(\xi)\widetilde{\mathcal{L}}(\xi)=L(\xi)I_m.
\end{equation}
Define the \(\,\mu\times m\,\) matrix \(\,\mathcal{C}(\xi)=\mathcal{B}(\xi)\widetilde{\mathcal{L}}(\xi).\,\)
The entries \(\,\mathcal C_{ij}(\xi',\xi_n)\,\) are polynomials in \(\,\xi_n.\,\)
Divide each \(\,\mathcal C_{ij}\,\) by \(\,L^+(\xi',\xi_n)\,\) and take the remainder of degree less than \(\,\mu\,\):
\[\mathcal C_{ij}(\xi',\xi_n)=q_{ij}(\xi',\xi_n)L^+(\xi',\xi_n)+c'_{ij}(\xi',\xi_n),\qquad
c'_{ij}(\xi',\xi_n)=\sum\nolimits_{l=1}^\mu \mathcal C_l^{(i,j)}(\xi')\,\xi_n^{l-1}.\]
Now, assemble a \(\,\mu\times (m\mu)\,\) matrix \(\,\mathscr C'(\xi')\,\) whose \(\,i\,\)-th row is
\[\bigl(\mathcal C_1^{(i,1)}(\xi'),\dots,\mathcal C_1^{(i,m)}(\xi'),\;
\mathcal C_2^{(i,1)}(\xi'),\dots,\mathcal C_2^{(i,m)}(\xi'),\;
\dots,\;
\mathcal C_\mu^{(i,1)}(\xi'),\dots,\mathcal C_\mu^{(i,m)}(\xi')\bigr).\]
Then the condition has the following form:

\medskip
\begin{center}
The boundary operator \(\,\mathcal{B}\,\) is said to satisfy the Shapiro-Lopatinskii condition relative to \(\,\mathcal{L}\,\) in the domain \(\,\R^{n-1}\setminus\U_0\,\) if for every \(\,\xi'\in\R^{n-1}\setminus\U_0\,\) rows of the polynomial matrix \(\,\mathscr C'(\xi')\,\) are linearly independent, or, in other words, the matrix \(\,\mathcal C'(\xi')\,\) has rank \(\,\mu\,\) in \(\,\R^{n-1}\setminus\U_0\,\) (the full row rank).
\end{center}

\begin{remark}
It is easy to see that in the general case \(\,\operatorname{rank } \mathscr C' = \mu\,\) in \(\,\xi'\in\R^{n-1}\setminus\U_0\,\) is a necessary condition. In fact, we can show that if \(\,\det \LL\,\) does not have zero root in \(\,\xi'\in\R^{n-1}\setminus\U_0,\,\) then the last condition is equivalent to the general contour integral condition of the work (see \nameref{app:appendix}). For instance, Douglis-Nirenberg-Volevich homogeneous quasi-elliptic operators (\cite{DouNi1955, Volevich1960}) are an example of such operators.
\end{remark}

\bigskip
\subsection{Support of the Fourier transform}

The next theorem shows that, for solutions of \eqref{FourierBoundProbl} under the Shapiro–Lopatinskii condition, the Fourier transform can only be supported on the exceptional set \(\,\U_0.\,\)

\begin{theorem}\label{thm:supp}
Assume that \(\,\LL\,\) admits the dichotomy of roots across the real line and \(\,\mathcal{B}\,\) satisfies the Shapiro–Lopatinskii condition in the domain \(\,\R^{n-1}\setminus\U_0.\,\)  

\noindent Then any solution \(\,\widehat U \in \mathscr S'(\overline{\R^n_+})^m\,\) of the homogeneous boundary problem \eqref{FourierBoundProbl} has its support in the variable \(\,\xi'\,\) contained in \(\,\U_0\,\):
\[\operatorname{supp} \,_{\xi'}\widehat U \subseteq \U_0.\]
\end{theorem}

\begin{remark}
    In contrast to homogeneous equations in the whole space in \(\,\mathscr S'\,\) where \(\,\operatorname{supp_{\xi'}} \widehat U(\xi',x_n)\,\) is concentrated in the set \(\, \Xi = \big\{\xi' \in \R^{n-1}:\, \exists\, \xi_n \in \R\, \text{ s.t. } \,\det \LL(\xi', \xi_n) = 0\big\},\,\) nonzero solutions of homogeneous boundary problems \eqref{FourierBoundProbl} can have support \(\,\U_0 \subsetneq \Xi\,\) or  \(\,\U_0 \supsetneq \Xi\,\) depending on \(\,\N_0\,\) and \(\,\M_0.\,\)

    This can be demonstrated with the examples
    \[\begin{aligned}       
    &1.\;\begin{cases}
        (|\xi'|^2D_{x_n} + i)(D_{x_n}-i) \hat u = 0,\qquad\; x_n > 0,\\
        |\xi'|^2 \hat u\big|_{x_n=0} = 0,
    \end{cases}\\
    &2.\;\begin{cases}
    (|\xi'|^2D_{x_n} + i)(D_{x_n}-|\xi'|^2) \hat u = 0,\quad x_n > 0,\\
    |\xi'|^2 \hat u\big|_{x_n=0} = 0,
    \end{cases}\\
    &3.\;\begin{cases}
    (D_{x_n}^2 + |\xi'|^2)(D_{x_n}-|\xi'|^2) \hat u = 0,\quad\; x_n > 0,\\
    |\xi'|^2 \hat u\big|_{x_n=0} = 0, \quad |\xi'|^2 D_{x_n} \hat u\big|_{x_n=0} = 0,
    \end{cases}
    \end{aligned}
    \]
where the corresponding sets \(\,\mathcal N_0,\, \mathcal M_0,\, \mathcal U_0,\, \Xi\,\) and corresponding nonzero solutions are
\[
\begin{array}{c|c|c|c|c|c|c}
j
& \mathcal N_0^{(j)}
& \mathcal M_0^{(j)}
& \mathcal U_0^{(j)}
& \Xi^{(j)}
& \widehat u_j(\xi',x_n)
& \operatorname{supp} \,_{\xi'}\widehat u_j
\\ \hline
1
& \{0\}
& \varnothing
& \{0\}
& \varnothing
& \delta_0(\xi')e^{-x_n}
& \{0\}
\\[1mm]
2
& \{0\}
& \varnothing
& \{0\}
& \mathbb R^{n-1}
& \delta_0(\xi')
& \{0\}
\\[1mm]
3
& \varnothing
& \{0\}
& \{0\}
& \mathbb R^{n-1}
& \delta_0(\xi')
& \{0\}
\end{array}
\]

\end{remark}

\begin{remark}
    The matrix \eqref{BoundaryMatrix} can be degenerate in a broader set than \(\,\R^{n-1}\setminus\U_0,\,\) in that case the support of the solution should include the set of degeneracy of \eqref{BoundaryMatrix}.
\end{remark}

\begin{remark}
    The representations of tempered distributions \(\,\hat U \in \mathscr S'(\R^n)\,\) with\\ \(\,\operatorname{supp} \,_{\xi'}\widehat U \subseteq \U_0\,\) for some algebraic sets \(\,\U_0\,\) can also be found in \cite{AizenbudGourevitch2008}.
\end{remark}

\bigskip

\subsection{Solutions with support in the origin.}
\label{subsec:quasielliptic}

Consider a particular case of theorem~\ref{thm:supp}, where \(\,\U_0 = \{0\}.\,\)

It is well known (\cite{Schwartz1997, Hormander1964}) that a distribution \(\,u\,\) with support equal to \(\,\{0\}\,\) can be represented as a finite sum \(\,u = \sum_{\beta} c_\beta\, \partial_x^\beta \delta(x),\,\) and a distribution \(\,u\,\) with support equal to \(\,\{0\}\times K,\,\) where \(\,K\,\) is a compact set in \(\,\R\,\) can be represented as a finite sum \(\,u = \sum_{\beta'} c_{\beta'}(x_n)\, \partial_{x'}^{\beta'} \delta(x'),\,\) where \(\, c_{\beta'}(x_n)\,\) are distributions with compact support.
\smallskip
For tempered distributions with the support in \(\,\{0\}\times \R,\,\) the representation theorem below follows from \cite[Theorem~5.5.3]{AizenbudGourevitch2008} applied to \(\,M=\mathbb R^{n-1}\times\mathbb R\,\) and \(\,Z=\{0\}\times\mathbb R.\,\)
In this case, generalised Schwartz distributions on \(\,M\,\) are the usual tempered distributions, while the conormal bundle of \(\,Z\,\) in \(\,M\,\) is the trivial bundle \(\,CN_Z^M \simeq Z\times(\mathbb R^{n-1})^*.\,\)
After fixing the standard coordinates and densities, the filtration in \cite[Theorem~5.5.3]{AizenbudGourevitch2008} is the filtration by the order of the derivatives of \(\,\delta_0\,\) in the transversal variables \(\,x'.\,\) Its \(\,k\,\)-th successive quotient is therefore identified with \(\,\mathscr S'(\mathbb R) \otimes \operatorname{Sym}^k\bigl((\mathbb R^{n-1})^*\bigr),\,\) whose elements correspond, in the standard coordinates, to distributions of the form 
\[ \sum_{|\beta|=k} \partial_{x'}^\beta\delta_0(x')\otimes c_\beta(x_n), \qquad c_\beta\in\mathscr S'(\mathbb R). \]
Every generalised Schwartz distribution supported in \(\,Z\,\) belongs to some finite level \(\,F^N\,\) of this filtration. Its class in \(\,F^N/F^{N-1}\,\) can therefore be represented by a sum of the preceding form with \(\,|\beta|=N.\,\) Subtracting this sum leaves an element of \(\,F^{N-1}.\,\) Repeating the argument successively for the quotients \(\,F^{N-1}/F^{N-2},\ldots,F^0,\,\) we obtain 
\[ u(x',x_n) = \sum_{|\beta|\leq N} \partial_{x'}^\beta\delta_0(x') \otimes c_\beta(x_n), \qquad c_\beta\in\mathscr S'(\mathbb R). \]
Thus, the finiteness of the filtration level gives a globally finite sum, while the identification of the successive quotients with generalised Schwartz distributions on \(\,Z\simeq\mathbb R\,\) ensures that all the coefficient distributions \(\,c_\beta\,\) are tempered.

\smallskip
But for distributions of class \(\,\mathscr S'(\overline{\R^n_+})\,\) supported in \(\,\{0\}\times \overline{\R_+}\,\) the corresponding result does not seem to be published. Therefore, for \(\,\{0\}\times \overline{\R_+}\,\) we should prove the next lemma.

\begin{lemma}\label{lemma:deltas}
Let \(\,u\in \mathscr S'(\overline{\R^n_+})\,\) with the support contained in \(\,\{0\}\times\overline{\R_+}.\,\) 
Then \(\,u\,\) can be represented as
\[u(x) = \sum_{\beta' \in \mathcal I} c_{\beta'}(x_n)\; \partial_{x'}^{\beta'}\delta(x'),\]
where \(\,c_{\beta'}(x_n)\in \mathscr S'(\overline{\R_+})\,\) and \(\,\mathcal I\,\) is a finite set in \(\,(\mathbb{Z}_+)^{n-1}.\,\)
\end{lemma}

\bigskip
\section{Proof of Lemma~\ref{lemma:deltas}}
\label{sec:profOfLem}

In this section, we provide the proof of \Cref{lemma:deltas}. 
\begin{proof}

The proof copies the classic proof for functions with compact support in \(\,x_n,\,\) demonstrating that it is still valid for temperate distributions without the restriction on the support in the last variable.

An equivalent description of belonging a distribution \(\,u\,\) to the class
\(\,\mathscr S'(\overline{\R^n_+})\,\) is an estimate of the form
\begin{equation}
\label{eq:tempered-estimate}
  \bigl|\langle u,\varphi\rangle\bigr|
  \leq
  C
  \sum_{|\beta|\leq k}
  \sup_{(x',x_n)\in\overline{\mathbb R^n_+}}
  (1+|x'|+x_n)^N
  \bigl|\partial^\beta\varphi(x',x_n)\bigr|.
\end{equation}
for some \(\,C>0\,\) and \(\,k,N\in\mathbb N_0.\,\)

For every \(\,\varphi\in\mathscr S(\overline{\mathbb R^n_+}),\,\) choose
\(\,\psi\in \Cont^\infty_0(\mathbb R^{n-1})\,\) such that \(\, \psi(x')=1\, \text{ for } \,|x'|\leq 1.\,\)
Put
\begin{equation}
\label{eq:eta-definition}
  \eta(x',x_n)
  =
  \varphi(x',x_n)
  -
  \psi(x')
  \sum_{|\beta'|\leq k}
  \frac{x'^{\beta'}}{\beta'!}
  \partial_{x'}^{\beta'}\varphi(0,x_n).
\end{equation}
Then
\begin{equation}
\label{eq:eta-vanishing-jets}
  \partial_{x'}^{\beta'}\eta(0,x_n)=0,
  \qquad
  |\beta'|\leq k,
  \quad x_n\geq0.
\end{equation}
We claim that
\begin{equation}
\label{eq:eta-pairing-zero}
  \langle u,\eta\rangle=0.
\end{equation}
Choose \(\,\chi\in \Cont^\infty_0(\mathbb R^{n-1})\,\) such that \(\,\chi(x')=1\, \text{ for } \,|x'|\leq1,\,\) and define, for \(\,0<\varepsilon\leq1,\)
\[
  \chi_\varepsilon(x')
  =
  \chi\left(\frac{x'}{\varepsilon}\right).
\]
Because \(\, \operatorname{supp} \,u \subset\{0\}\times[0,\infty)\,\) and \(\,\chi_\varepsilon=1\,\) in a neighbourhood of \(\,x'=0,\,\) we have
\begin{equation}
\label{eq:localization-by-cutoff}
  \langle u,\eta\rangle
  =
  \langle u,\chi_\varepsilon\eta\rangle.
\end{equation}
By Taylor's formula and \eqref{eq:eta-vanishing-jets}, for every
multi-index \(\,\gamma'\,\) satisfying \(\,|\gamma'|\leq k,\,\) one has
\begin{equation}
\label{eq:taylor-remainder}
  \partial_{x'}^{\gamma'}\eta(x',x_n)
  =
  \sum_{|\rho'|=k+1-|\gamma'|}
  x'^{\rho'}
  \int_0^1
  \frac{|\rho'|}{\rho'!}(1-t)^{k-|\gamma'|}
  \partial_{x'}^{\gamma'+\rho'}
  \eta(tx',x_n)\,dt.
\end{equation}
Consequently, for every \(\,\beta_n\in\mathbb N_0\,\) and every
\(\,\ell\in\mathbb N_0,\,\) there exists a constant
\(\,C_{\beta_n,\ell,\varphi}>0\,\) such that
\begin{equation}
\label{eq:taylor-remainder-estimate}
  \left| \partial_{x'}^{\gamma'}\partial_{x_n}^{\beta_n}\eta(x',x_n) \right| \leq
  C_{\beta_n,\ell,\varphi}\,
  |x'|^{k+1-|\gamma'|}
  (1+x_n)^{-\ell}
\end{equation}
whenever \(\,|x'|\leq1\,\) and \(\,|\gamma'|\leq k.\,\)
Let \(\, \beta=(\beta',\beta_n), \quad |\beta|\leq k.\,\) Leibniz's formula gives
\begin{equation}
\label{eq:leibniz-cutoff}
  \partial^\beta(\chi_\varepsilon\eta)
  =
  \sum_{\gamma'\leq\beta'}
  \binom{\beta'}{\gamma'}
  \varepsilon^{-|\beta'-\gamma'|}
  \left(\partial^{\beta'-\gamma'}\chi\right)
  \left(\frac{x'}{\varepsilon}\right)
  \partial_{x'}^{\gamma'}
  \partial_{x_n}^{\beta_n}\eta(x',x_n).
\end{equation}
On the support of \(\,\left(\partial^{\beta'-\gamma'}\chi\right) \left(\frac{x'}{\varepsilon}\right)\,\) one has \(\,|x'|\leq R\varepsilon\,\) for some \(\,R>0\,\) independent of \(\,\varepsilon.\,\) For \(\,0<\varepsilon\leq\min\{1,R^{-1}\},\,\) the estimate \eqref{eq:taylor-remainder-estimate} applies on this support. Hence \eqref{eq:taylor-remainder-estimate} implies
\begin{multline} \label{eq:scaled-remainder-estimate}
  \bigg|
  \varepsilon^{-|\beta'-\gamma'|}
  \left(\partial^{\beta'-\gamma'}\chi\right)
  \left(\frac{x'}{\varepsilon}\right)
  \partial_{x'}^{\gamma'}
  \partial_{x_n}^{\beta_n}\eta(x',x_n)
  \bigg|\\
  \qquad\leq
  C_{\beta,\gamma',\ell,\varphi}\,
  \varepsilon^{-|\beta'-\gamma'|}
  \varepsilon^{k+1-|\gamma'|}
  (1+x_n)^{-\ell} =
  C_{\beta,\gamma',\ell,\varphi}\,
  \varepsilon^{k+1-|\beta'|}
  (1+x_n)^{-\ell}.
\end{multline}
Since \(\,|\beta'|\leq|\beta|\leq k,\,\) it follows that \(\,k+1-|\beta'|\geq1.\,\)

\noindent Taking \(\,\ell>N,\,\) for every \(\,|\beta|\leq k\,\) we therefore obtain
\begin{equation}
\label{eq:schwartz-seminorm-decay}
  \sup_{\overline{\mathbb R^n_+}}
  (1+|x'|+x_n)^N
  \left|
  \partial^\beta(\chi_\varepsilon\eta)(x',x_n)
  \right|
  \leq
  C_{\beta,\varphi}\,\varepsilon.
\end{equation}
Applying \eqref{eq:tempered-estimate} to
\(\,\chi_\varepsilon\eta,\,\) we obtain
\begin{equation}
\label{eq:eta-pairing-estimate}
\begin{aligned}
  \bigl|\langle u,\eta\rangle\bigr|
  &=
  \bigl|\langle u,\chi_\varepsilon\eta\rangle\bigr|
  \\
  &\leq
  C
  \sum_{|\beta|\leq k}
  \sup_{\overline{\mathbb R^n_+}}
  (1+|x'|+x_n)^N
  \left|
  \partial^\beta(\chi_\varepsilon\eta)(x',x_n)
  \right|
  \leq C_\varphi\,\varepsilon.
\end{aligned}
\end{equation}
Letting \(\,\varepsilon\to0\,\) proves
\eqref{eq:eta-pairing-zero}.
It now follows from \eqref{eq:eta-definition} and \eqref{eq:eta-pairing-zero} that
\begin{equation}
\label{eq:pairing-by-transverse-jets}
  \langle u,\varphi\rangle
  =
  \sum_{|\beta'|\leq k}
  \Big\langle
  u,
  \psi(x')
  \frac{x'^{\beta'}}{\beta'!}
  \partial_{x'}^{\beta'}\varphi(0,x_n)
  \Big\rangle.
\end{equation}

For \(\,|\beta'|\leq k,\,\) define distributions \(\,c_{\beta'}\,\) by
\begin{equation}
\label{eq:coefficient-distributions}
  \langle c_{\beta'},\,g\rangle
  =
  \Big\langle u,
  \frac{(-x')^{\beta'}}{\beta'!}\psi(x')\,g(x_n)
  \Big\rangle,
  \qquad
  g\in\mathscr S([0,\infty)).
\end{equation}
The estimate \eqref{eq:tempered-estimate} shows that \(\,c_{\beta'}\in\mathscr S'([0,\infty)).\,\)

\noindent Moreover,
\begin{equation}
\label{eq:delta-derivative-pairing}
\begin{aligned}
  \big\langle
  \partial_{x'}^{\beta'}\delta(x')\otimes c_{\beta'}(x_n),\,&
  \varphi(x',x_n)
  \big\rangle\\
  &=
  \big\langle
  c_{\beta'},\,
  (-\partial_{x'})^{\beta'}\varphi(0,x_n)
  \big\rangle  
  =
  \big\langle
  u,\,
  \psi(x')\frac{x'^{\beta'}}{\beta'!}
  \partial_{x'}^{\beta'}\varphi(0,x_n)
  \big\rangle.
\end{aligned}
\end{equation}
Combining
\eqref{eq:pairing-by-transverse-jets}--%
\eqref{eq:delta-derivative-pairing}, we conclude that
\[
  \langle u,\varphi\rangle
  =
  \sum_{|\beta'|\leq k}
  \left\langle
  \partial_{x'}^{\beta'}\delta(x')
  \otimes c_{\beta'}(x_n),
  \varphi
  \right\rangle,
\]
thus
\[u
  =
  \sum_{|\beta'|\leq k}
  \partial_{x'}^{\beta'}\delta(x')
  \otimes c_{\beta'}(x_n),
  \qquad
  c_{\beta'}\in\mathscr S'([0,\infty)). \qedhere\]

\end{proof}
\bigskip

\section{Proofs of the main theorems}
\label{sec:profOfThms}
In this section, we provide the proofs of \Cref{thm:gensol,thm:supp}.

\subsection{Proof of Theorem~\ref{thm:gensol}}


\begin{proof}

Throughout the proof, we write
\[\mathcal L(\xi',\lambda)
   =\sum_{j=0}^{t}A_j(\xi')\lambda^{j},
\qquad
L(\xi',\lambda)
   =\det\mathcal L(\xi',\lambda),\]
and fix \(\,\xi'\in\Omega=\mathbb R^{n-1}\setminus\mathcal N_0.\,\)
The dependence on \(\,\xi'\,\) will occasionally be suppressed when this
causes no ambiguity.

\smallskip
\textbf{1. Reducing the equation \eqref{FourierMainEquation} to a first-order system.}

\noindent With a solution \(\,\widehat U,\,\) associate its
companion vector
\begin{equation} \label{CompanionVector}
\mathcal W:=
\begin{pmatrix}
\widehat U\\
D_n\widehat U\\
\vdots\\
D_n^{t-1}\widehat U
\end{pmatrix}.
\end{equation}
Introduce the \(\,mt\times mt\,\) block matrices
\[\mathscr E(\xi')
:=
\begin{pmatrix}
I_m & 0   & \cdots & 0   & 0\\
0   & I_m & \cdots & 0   & 0\\
\vdots & \vdots & \ddots & \vdots & \vdots\\
0   & 0   & \cdots & I_m & 0\\
0   & 0   & \cdots & 0   & A_t(\xi')
\end{pmatrix}\]
and
\[\mathscr A(\xi')
:=
\begin{pmatrix}
0 & I_m & 0 & \cdots & 0\\
0 & 0 & I_m & \cdots & 0\\
\vdots & \vdots & \ddots & \ddots & \vdots\\
0 & 0 & \cdots & 0 & I_m\\
-A_0(\xi') & -A_1(\xi') & \cdots
            & -A_{t-2}(\xi') & -A_{t-1}(\xi')
\end{pmatrix}.\]
Then \(\,\mathcal W\,\) satisfies
\begin{equation} \label{pencilEquation}
\mathscr E(\xi')D_n \mathcal W=\mathscr A(\xi')\mathcal W.
\end{equation}
Indeed, the first \(\,t-1\,\) block rows are precisely the identities
Thus the equations
\[\mathcal L(\xi',D_n)\widehat U = 0
\quad\text{and}\quad
\mathscr E(\xi')D_n \mathcal W=\mathscr A(\xi')\mathcal W\]
are equivalent under the above correspondence.

\noindent Consider the matrix pencil \(\, \mathscr P(\xi',\lambda) :=\lambda \mathscr E(\xi')-\mathscr A(\xi').\,\)
The direct multiplication gives
\[\mathscr P(\xi',\lambda)\begin{pmatrix}
I_m\\
\lambda I_m\\
\vdots\\
\lambda^{t-1}I_m
\end{pmatrix}
=
\begin{pmatrix}
0\\
\vdots\\
0\\
\mathcal L(\xi',\lambda)
\end{pmatrix}.\]
In particular,
\[\det \mathscr P(\xi',\lambda)
   =\det\mathcal L(\xi',\lambda)
   =L(\xi',\lambda).\]
Since \(\,\xi'\in\Omega,\,\) the polynomial \(\,L(\xi',\cdot)\,\) is not identically zero. Hence the pencil \(\,\mathscr P(\xi',\lambda)\,\) is regular.

\smallskip
\textbf{2. Matrix pencil identities.}

\noindent For \(\,0\leq k\leq t-1,\,\) define
\[H_k(\xi',\lambda)
   :=\sum_{j=0}^{t-k-1}
       A_{t-j}(\xi')\lambda^{t-k-1-j}.\]
Thus,
\[H_k(\xi',\lambda)
 =
A_t(\xi')\lambda^{t-k-1}
 +A_{t-1}(\xi')\lambda^{t-k-2}
 +\cdots
 +A_{k+1}(\xi'),\]
and we set
\[\mathcal H(\xi',\lambda)
  :=
  \bigl(
    H_0(\xi',\lambda)\ \
    H_1(\xi',\lambda)\ \
    \cdots\
    H_{t-1}(\xi',\lambda)
  \bigr).\]
We claim that
\begin{equation} \label{ResolvIdent}
\mathscr P(\xi',\lambda)^{-1}\mathscr E(\xi')
 =
\begin{pmatrix}
I_m\\
\lambda I_m\\
\vdots\\
\lambda^{t-1}I_m
\end{pmatrix}\mathcal L(\xi',\lambda)^{-1}
\mathcal H(\xi',\lambda)+Q(\lambda),
\end{equation}
where \(\,Q(\lambda)\,\) is the block polynomial matrix whose
\(\,(k,p)\,\)-block, with \(\,0\leq k,p\leq t-1,\,\) is
\[Q_{kp}(\lambda)
=
\begin{cases}
-\lambda^{k-1-p}I_m,
   & 0\leq p<k\leq t-1,\\
0,
   & 0\leq k\leq p\leq t-1.
\end{cases}\]
To verify this formula, let
\[X=
\begin{pmatrix}
X_0\\
X_1\\
\vdots\\
X_{t-1}
\end{pmatrix},
\qquad
Y=
\begin{pmatrix}
Y_0\\
Y_1\\
\vdots\\
Y_{t-1}
\end{pmatrix},\]
and consider the equation
\[\mathscr P(\xi',\lambda)X=\mathscr E(\xi')Y.\]
Its first \(\,t-1\,\) block rows give
\[\lambda X_k-X_{k+1}=Y_k,
\qquad k=0,\ldots,t-2.\]
Consequently,
\[X_k
   =\lambda^kX_0
      -\sum_{p=0}^{k-1}\lambda^{k-1-p}Y_p,
\qquad k=1,\ldots,t-1.
\]
Substitution into the last block row gives
\[
\mathcal L(\xi',\lambda)X_0
   =\sum_{p=0}^{t-1}\mathcal H_p(\xi',\lambda)Y_p.\]
Therefore,
\[X_0
   =\mathcal L(\xi',\lambda)^{-1}
      \sum_{p=0}^{t-1}\mathcal H_p(\xi',\lambda)Y_p,\]
and the claimed expression for \(\,\mathscr P^{-1}\mathscr E\,\) follows.

\smallskip
\textbf{3. Fundamental matrix of solutions and contour integral identities.}

\noindent Let \(\,\Gamma(\xi')\,\) be a positively oriented contour enclosing all
roots of \(\,L(\xi',\cdot).\,\) Define
\[\mathscr G(\xi',x_n)
  :=
  \frac{1}{2\pi i}
  \int_{\Gamma(\xi')}
    e^{i\lambda x_n}
    \mathscr P(\xi',\lambda)^{-1}\mathscr E(\xi')\,d\lambda\]
and
\[\Pi(\xi')
  :=\mathscr G(\xi',0)
  =
  \frac{1}{2\pi i}
  \int_{\Gamma(\xi')}
    \mathscr P(\xi',\lambda)^{-1}\mathscr E(\xi')\,d\lambda.\]
Locally in \(\,\xi',\,\) the contour may be chosen
independently of \(\,\xi'.\,\) Differentiation under the integral sign
then shows that \(\,\mathscr G\,\) and \(\,\Pi\,\) depend smoothly on their
arguments.

\noindent The resolvent identities for the regular matrix pencil
\(\,\mathscr P(\xi',\lambda),\,\) followed by integration over the contour, give
\[\Pi(\xi')^2=\Pi(\xi').\]
To show this identity, choose two positively oriented contours \(\,\Gamma_1(\xi')\,\) and \(\,\Gamma_2(\xi')\,\) containing the roots of \(\,L(\xi',\cdot)\,\) and such that \(\,\Gamma_1\,\) lies within the domain enclosed by \(\,\Gamma_2.\,\)
By contour deformation, \(\,\Pi(\xi')\,\) can be represented using either
contour. Hence,
\[\begin{aligned}
    \Pi(\xi')^2
    &=
    \frac{1}{(2\pi i)^2}
    \int_{\Gamma_2(\xi')}
    \int_{\Gamma_1(\xi')}
    \mathscr P(\xi',\lambda)^{-1}
    \mathscr E(\xi')
    \mathscr P(\xi',\mu)^{-1}
    \mathscr E(\xi')
    \,d\mu\,d\lambda .
\end{aligned}\]
Since \(\, \mathscr P(\xi',\mu)-\mathscr P(\xi',\lambda)
    =
    (\mu-\lambda)\mathscr E(\xi'),\,\)

\noindent the resolvent identity gives
\[\begin{aligned}
    \mathscr P(\xi',\lambda)^{-1}
    \mathscr E(\xi')
    \mathscr P(\xi',\mu)^{-1}
    &=
    \frac{
        \mathscr P(\xi',\lambda)^{-1}
        -
        \mathscr P(\xi',\mu)^{-1}
    }{\mu-\lambda};
\end{aligned}\]
consequently,
\[\Pi(\xi')^2
    =
    \frac{1}{(2\pi i)^2}
    \int_{\Gamma_2(\xi')}
    \int_{\Gamma_1(\xi')}
    \frac{
        \mathscr P(\xi',\lambda)^{-1}
        -
        \mathscr P(\xi',\mu)^{-1}
    }{\mu-\lambda}
    \mathscr E(\xi')
    \,d\mu\,d\lambda .\]
For each fixed \(\,\lambda\in\Gamma_2(\xi'),\,\) the point \(\,\lambda\,\) lies
outside \(\,\Gamma_1(\xi'),\,\) and therefore\\ \(\,\int_{\Gamma_1(\xi')} \frac{1}{\mu-\lambda}\,d\mu=0.\)
    
\noindent Thus, the term containing
\(\,\mathscr P(\xi',\lambda)^{-1}\,\) vanishes. On the other hand, for every
fixed \(\,\mu\in\Gamma_1(\xi'),\,\) the point \(\,\mu\,\) lies inside
\(\,\Gamma_2(\xi'),\,\) and the Cauchy integral formula yields \(\,\frac{1}{2\pi i}\int_{\Gamma_2(\xi')} \frac{-1}{\mu-\lambda}\,d\lambda = 1,\,\) and consequently, 
\[\Pi(\xi')^2
    =
    \frac{1}{2\pi i}
    \int_{\Gamma_1(\xi')}
    \mathscr P(\xi',\mu)^{-1}
    \mathscr E(\xi')
    \,d\mu
    =
    \Pi(\xi').\]
Moreover,
\[\qquad \mathscr G(\xi',x_n)\mathscr G(\xi',y_n)
   =\mathscr G(\xi',x_n+y_n),\]
and therefore
\[\mathscr G(\xi',x_n)\mathscr G(\xi',-x_n)
 =\mathscr G(\xi',-x_n)\mathscr G(\xi',x_n)
 =\Pi(\xi').\]
Thus \(\,\Pi(\xi')\,\) is the projector onto the space of admissible initial data for the linearised system, while \(\,\mathscr G(\xi',x_n)\,\) is the corresponding evolution matrix.

\smallskip
\textbf{4. Equivalence of first order systems on the subspace of initial data.}

\noindent Define
\[\mathscr T(\xi')
  :=
  \frac{1}{2\pi i}
  \int_{\Gamma(\xi')}
    \lambda \mathscr P(\xi',\lambda)^{-1}\mathscr E(\xi')\,d\lambda.\]
Differentiating under the integral sign, we obtain
\[D_n\mathscr G(\xi',x_n)
   =\mathscr T(\xi')\mathscr G(\xi',x_n)
   =\mathscr G(\xi',x_n)\mathscr T(\xi').\]
The same double contour identities imply
\[\mathscr T(\xi')\Pi(\xi')
 =\Pi(\xi')\mathscr T(\xi')
 =\mathscr T(\xi')\]
and
\[\mathscr E(\xi')\mathscr T(\xi')
   =\mathscr A(\xi')\Pi(\xi').\]
Consequently, every solution of
\[D_n \mathcal W=\mathscr T(\xi')\mathcal W,
\qquad
\Pi(\xi')\mathcal W=\mathcal W,\]
satisfies
\[\mathscr E(\xi')D_n \mathcal W
   =\mathscr E(\xi')\mathscr T(\xi')\mathcal W
   =\mathscr A(\xi')\Pi(\xi')\mathcal W
   =\mathscr A(\xi')\mathcal W.\]
Conversely, every distributional solution of \(\,\mathscr E(\xi')D_n \mathcal W=\mathscr A(\xi')\mathcal W \,\) satisfies
\[\Pi(\xi')\mathcal W=\mathcal W
\qquad\text{and}\qquad
D_n \mathcal W=\mathscr T(\xi')\mathcal W.\]
Indeed, from \(\,\mathscr P(\xi',\lambda) =\lambda \mathscr E(\xi')-\mathscr A(\xi')\,\) we have 
\begin{equation}\label{invpenclident}
\mathscr P(\xi',\lambda)^{-1}\mathscr A(\xi') = \lambda \mathscr P(\xi',\lambda)^{-1}\mathscr E(\xi') - I,
\end{equation}
and thus 
\begin{align*}   
D_n &\mathcal W = \Pi D_n \mathcal W = \frac{1}{2\pi i}
    \int_{\Gamma(\xi')}
    \mathscr P(\xi',\lambda)^{-1}\mathscr E(\xi') D_n\mathcal W\,d\lambda \\
    & = \frac{1}{2\pi i}
    \int_{\Gamma(\xi')}
    \mathscr P(\xi',\lambda)^{-1}\mathscr A(\xi')\,d\lambda\, \mathcal W = \frac{1}{2\pi i}
    \int_{\Gamma(\xi')}
    \lambda \mathscr P(\xi',\lambda)^{-1}\mathscr E(\xi')\,d\lambda\, \mathcal W = \mathscr T(\xi')\mathcal W.
\end{align*}
To see the first identity write the inverse pencil as
\[
\mathscr{P}(\xi',\lambda)^{-1}
=
R(\xi',\lambda)+Q(\xi',\lambda),
\]
where \(\,R(\xi',\lambda)\,\) is strictly proper in \(\,\lambda\,\) and
\(\,Q(\xi',\lambda)\,\) is a polynomial matrix.
Since
\[\mathscr{P}(\xi',\lambda)^{-1}
=
\frac{\operatorname{adj}\mathscr{P}(\xi',\lambda)}
     {\det\mathscr{P}(\xi',\lambda)},\]
the polynomial part \(\,\mathscr Q(\xi',\lambda)\,\) is obtained by dividing each
entry of \(\,\operatorname{adj}\mathscr{P}(\xi',\lambda)\,\) by
\(\,\det\mathscr{P}(\xi',\lambda).\,\)
All coefficients of these two polynomials are smooth functions of
\(\,\xi'.\,\)
In the polynomial division algorithm, every coefficient of the quotient
is obtained from these coefficients by finitely many additions,
multiplications and divisions by \(\,a_N(\xi').\,\)
Since \(\,a_N\,\) is smooth and nonvanishing on \(\,\Omega,\,\) its reciprocal
\(\,a_N^{-1}\,\) is smooth there.
Hence every coefficient of \(\,\mathscr Q(\xi',\lambda)\,\) is smooth on \(\,\Omega.\,\)

\noindent Substituting \(\,\mathscr{P}^{-1}=\mathscr R+\mathscr Q\,\) into \eqref{invpenclident} gives
\begin{equation} \label{rationalidentity}
\mathscr R(\xi',\lambda)\mathscr A
+
\mathscr Q(\xi',\lambda)\mathscr A
=
\lambda \mathscr R(\xi',\lambda)\mathscr E
+
\lambda \mathscr Q(\xi',\lambda)\mathscr E
-I.
\end{equation}
Because \(\,\mathscr R\,\) is strictly proper, the polynomial part of
\(\,\lambda \mathscr R(\xi',\lambda)\mathscr E(\xi')\,\) is the constant matrix \(\,\lim_{\lambda\to\infty}
\lambda \mathscr R(\xi',\lambda)\mathscr E(\xi').\)

\noindent On the other hand, by the residue theorem,
\[
\Pi(\xi')
=
\frac{1}{2\pi i}
\int_\Gamma
\mathscr{P}(\xi',\lambda)^{-1}\mathscr E\,d\lambda
=
\frac{1}{2\pi i}
\int_\Gamma
\mathscr R(\xi',\lambda)\mathscr E\,d\lambda
=
\lim_{\lambda\to\infty}
\lambda \mathscr R(\xi',\lambda)\mathscr E,
\]
because the polynomial matrix \(\,\mathscr Q(\xi',\lambda)\mathscr E(\xi')\,\) has zero
contour integral and \(\,\Gamma\,\) encloses all finite poles.
Taking the polynomial parts of both sides of \eqref{rationalidentity}, we therefore obtain
the polynomial identity
\begin{equation} \label{ratfrompolynident}
\mathscr Q(\xi',\lambda)\mathscr A
=
\lambda \mathscr Q(\xi',\lambda)\mathscr E
+\Pi(\xi') -I.
\end{equation}
Now let \(\,\mathcal W\,\) be a distributional solution of \(\,\mathscr E(\xi')D_n\mathcal W
=
\mathscr A(\xi')\mathcal W.\)

\noindent Replacing \(\,\lambda\,\) by \(\,D_n\,\) in \eqref{ratfrompolynident} and applying the resulting
differential operator to \(\,\mathcal W,\,\) we obtain
\begin{equation}\label{difratpolid}
\mathscr Q(\xi',D_n)\mathscr A \mathcal W
=
D_n\mathscr Q(\xi',D_n)\mathscr E \mathcal W
+
(\Pi-I)\mathcal W.
\end{equation}
The left-hand side of \eqref{difratpolid} becomes
\[
\mathscr Q(\xi',D_n)\mathscr A \mathcal W
=
\mathscr Q(\xi',D_n)\mathscr E D_n\mathcal W
=
D_n\mathscr Q(\xi',D_n)\mathscr E \mathcal W.
\]
Thus the first terms on the two sides of \eqref{difratpolid} cancel, and we obtain
\[
(\Pi-I)\mathcal W=0.
\]
Consequently,
\[\Pi(\xi')\mathcal W=\mathcal W.\qquad\qquad\qquad\]
Therefore, on the space of admissible initial data, the linearised system
is equivalent to the first-order system generated by \(\,\mathscr T.\,\)

\smallskip
\textbf{5. Derivation of the solution.}

\noindent Let now \(\,\mathcal W\in\mathscr D'(\Omega\times\mathbb R_+)^{mt}\,\) be a distributional solution of the linearised system. 
Set
\[\mathcal C(\xi',x_n)
  :=\mathscr G(\xi',-x_n)\mathcal W(\xi',x_n).\]
This product is well defined because \(\,\mathscr G\,\) is smooth. Since
\[
D_n\mathscr G(\xi',-x_n)
   =-\mathscr G(\xi',-x_n)\mathscr T(\xi'),
\]
the distributional product rule gives
\begin{align*}
D_nC
 &=
 D_n\bigl(
   \mathscr G(\xi',-x_n)\mathcal W(\xi',x_n)
 \bigr)
\\
 &=
 -\mathscr G(\xi',-x_n)\mathscr T(\xi')\mathcal W(\xi',x_n)
 +\mathscr G(\xi',-x_n)D_n \mathcal W(\xi',x_n) = 0.
\end{align*}
Hence \(\,C\,\) is independent of \(\,x_n.\,\) Therefore, there exists \(\,\mathcal C_0\in\mathscr D'(\Omega)^{mt}\,\)
such that
\[
\mathscr G(\xi',-x_n)\mathcal W(\xi',x_n)=\mathcal C_0(\xi').
\]
Multiplying this identity by \(\,\mathscr G(\xi',x_n)\,\) and using
\[
\mathscr G(\xi',x_n)\mathscr G(\xi',-x_n)=\Pi(\xi'),
\qquad
\Pi(\xi')\mathcal W=\mathcal W,
\]
we obtain
\[\mathcal W(\xi',x_n)
   =\mathscr G(\xi',x_n)\mathcal C_0(\xi').\qquad\qquad\]
Furthermore, 
\[
\Pi(\xi')\mathcal C_0=\mathcal C_0.
\]
Indeed,
\[
\Pi(\xi')\mathcal C_0
 =\Pi(\xi')\mathscr G(\xi',-x_n)\mathcal W
 =\mathscr G(\xi',-x_n)\mathcal W
 =\mathcal C_0.
\]
It remains to identify the block rows of \(\,\mathscr G.\,\) Since
\(\,Q(\lambda)\,\) in \eqref{ResolvIdent} is polynomial in \(\,\lambda,\,\) the matrix-valued
function \(\,\lambda\longmapsto e^{i\lambda x_n}Q(\lambda)\,\) is entire, and thus its integral over \(\,\Gamma(\xi')\,\) vanishes.
Using the formula for \(\,\mathscr P^{-1}\mathscr E,\,\) we obtain
\[
\mathscr G(\xi',x_n)
 =
\frac{1}{2\pi i}
\int_{\Gamma(\xi')}
 e^{i\lambda x_n}
 \begin{pmatrix}
I_m\\
\lambda I_m\\
\vdots\\
\lambda^{t-1}I_m
\end{pmatrix}
 \mathcal L(\xi',\lambda)^{-1}
\mathcal H(\xi',\lambda)\,d\lambda.
\]
Define
\[
\mathcal G(\xi',x_n)
 :=
\frac{1}{2\pi i}
\int_{\Gamma(\xi')}
 e^{i\lambda x_n}
 \mathcal L(\xi',\lambda)^{-1}
\mathcal H(\xi',\lambda)\,d\lambda.
\]
The preceding contour representation implies
\[
\mathscr G(\xi',x_n)
 =
\begin{pmatrix}
\mathcal G(\xi',x_n)\\
D_n\mathcal G(\xi',x_n)\\
\vdots\\
D_n^{t-1}\mathcal G(\xi',x_n)
\end{pmatrix}.
\]
The columns of \(\,\mathcal G\,\) solve the original equation:
\[
\mathcal L(\xi',D_n)
   \mathcal G(\xi',x_n) = 0.
\]
Moreover, \(\,\mathcal G
 \in \Cont^\infty(\Omega\times\mathbb R)^{m\times mt}.\,\)
This follows by choosing the contour locally uniformly in \(\,\xi'\,\)
and differentiating under the integral sign.

Finally, let \(\,\widehat U
 \in\mathscr D'(\Omega\times\mathbb R_+)^m\,\)
be a distributional solution of \eqref{FourierMainEquation} and let \eqref{CompanionVector} be its companion vector. By the representation proved above, there
exists
\[
\mathcal C_0\in\mathscr D'(\Omega)^{mt}
\quad \text{ such that } \quad
\Pi \mathcal C_0=\mathcal C_0,
\]
such that
\[\mathcal W(\xi',x_n)
   =\mathscr G(\xi',x_n)\mathcal C_0(\xi').\qquad\qquad\]
Taking the first block row gives
\[
\widehat U(\xi',x_n)
   =\mathcal G(\xi',x_n)\mathcal C_0(\xi').
\]
Under the normalisation \(\,\Pi \mathcal C_0=\mathcal C_0,\,\) the coefficient \(\,\mathcal C_0\,\) is
unique. Indeed, suppose that
\[
\mathcal G(\xi',x_n)\mathcal C_0(\xi') = 0.
\]
Then all its \(\,D_n\,\)-derivatives up to order \(\,t-1\,\) vanish, and hence
\[
\mathscr G(\xi',x_n)\mathcal C_0(\xi') = 0.
\]
Multiplying by \(\,\mathscr G(\xi',-x_n),\,\) we obtain
\[
0 = \mathscr G(\xi',-x_n)\mathscr G(\xi',x_n)\mathcal C_0(\xi') = \mathscr G(\xi',0)\mathcal C_0(\xi') = \Pi(\xi')\mathcal C_0(\xi') = \mathcal C_0(\xi').
\]
This proves both the asserted representation and its uniqueness.
\end{proof}
\bigskip

\subsection{Proof of Theorem~\ref{thm:supp}}

\begin{proof}
\textbf{1. Separating exponentially growing solutions and solutions growing at most as polynomials.}

Since \(\,L^+(\xi',\cdot)\,\) and \(\,L^-(\xi',\cdot)\,\) have no common roots in \(\,\Omega_0,\,\) for every \(\,\xi'_0\in\Omega_0\,\) there exists a relatively
compact neighbourhood \(\,V\Subset\Omega_0\,\) of \(\,\xi'_0,\,\) \(\,\delta>0\,\) and two disjoint positively
oriented contours \(\,\Gamma_+\,\) and \(\,\Gamma_-\,\) such that for every
\(\,\xi'\in V,\,\) \(\,\Gamma_+\,\) encloses the roots satisfying \(\,\operatorname{Im}\lambda\geq 0,\,\) whereas \(\,\Gamma_-\,\) encloses the roots satisfying \(\,\operatorname{Im}\lambda\leq-\delta.\,\)

\noindent Define the \(\,\Pi_+\,\) and \(\,\Pi_-\,\) projectors corresponding to the roots enclosed by \(\,\Gamma_+\,\) and \(\,\Gamma_-\,\) respectively.
\[
\Pi_\pm(\xi')
:=
\frac{1}{2\pi i}
\int_{\Gamma_\pm}
\mathscr P(\xi',\lambda)^{-1}\mathscr E(\xi')\,d\lambda.
\]
The same resolvent identity gives
\[
\Pi_\pm^2=\Pi_\pm,
\qquad
\Pi_+\Pi_-=\Pi_-\Pi_+=0,
\qquad
\Pi=\Pi_++\Pi_-,
\]
where \(\,\Pi\,\) is the projector onto the space of admissible initial data occurring in
Theorem~\ref{thm:gensol}.

\noindent It should also be noticed that rank \(\,\Pi_+\,\) is \(\,\mu,\,\) as 
\begin{align*}
rank\, \Pi_+ = tr\, \Pi_+ &= \frac{1}{2\pi i} \int_{\Gamma_+} tr\, \big(\mathscr P(\xi',\lambda)^{-1}\mathscr E(\xi')\big)\,d\lambda 
\\&=\frac{1}{2\pi i}
\int_{\Gamma_+} tr\, \big(\mathscr P(\xi',\lambda)^{-1}\partial_\lambda \mathscr P(\xi',\lambda)\big)\,d\lambda \\
&= \frac{1}{2\pi i} \int_{\Gamma_+} \frac{\partial_\lambda \det \mathscr P(\xi',\lambda)}{\det \mathscr P(\xi',\lambda)}\,d\lambda = \mu .
\end{align*}
Define
\begin{equation*} \label{evolution_+}
\mathscr G_\pm(\xi',x_n)
:=
\frac{1}{2\pi i}
\int_{\Gamma_\pm}
e^{i\lambda x_n}
\mathscr P(\xi',\lambda)^{-1}\mathscr E(\xi')\,d\lambda.
\end{equation*}
If \(\,S_0=(I_m,0,\ldots,0),\,\) then the two parts of the fundamental matrix of solutions are
\begin{equation*} \label{fund_+}
\mathcal G_\pm(\xi',x_n)
:=
S_0\mathscr G_\pm(\xi',x_n)
=
\frac{1}{2\pi i}
\int_{\Gamma_\pm}
e^{i\lambda x_n}
\mathcal L(\xi',\lambda)^{-1}
\mathcal H(\xi',\lambda)\,d\lambda.
\end{equation*}%
By contour deformation,
\[
\mathscr G=\mathscr G_++\mathscr G_-,
\qquad
\mathcal G=\mathcal G_++\mathcal G_-.
\]
The same double-contour argument as for \(\,\Pi^2=\Pi\,\) gives
\[\mathscr G_\pm(x_n)\Pi_\pm=\mathscr G_\pm(x_n),
\qquad
\mathscr G_\pm(x_n)\Pi_\mp=0,\]
\[\mathcal G_\pm(x_n)\Pi_\pm=\mathcal G_\pm(x_n),
\qquad
\mathcal G_\pm(x_n)\Pi_\mp=0.\]

By Theorem~\ref{thm:gensol}, on \(\,\Omega_0\times\mathbb R_+\,\) the solution has the
representation
\[\widehat U(\xi',x_n)
=
\mathcal G(\xi',x_n)\mathcal C(\xi'),
\qquad
\Pi \mathcal C=\mathcal C,\]
where \(\,\mathcal C\in\mathscr D'(\Omega_0)^{mt}\,\) is uniquely determined by the normalisation \(\,\Pi \mathcal C=\mathcal C.\,\)

\noindent Set \(\, \mathcal C_+:=\Pi_+C\) and 
\(
\mathcal C_-:=\Pi_-\mathcal C.\,\) Since \(\, \Pi=\Pi_++\Pi_-\,\) and \(\,\Pi \mathcal C=\mathcal C,\,\) we have \(\,\mathcal C=\mathcal C_+ + \mathcal C_-.\)

\noindent Moreover, \(\, \Pi \mathcal C_\pm=\mathcal C_\pm.\,\)
Indeed,
\[\Pi \mathcal C_\pm
=
(\Pi_++\Pi_-)\Pi_\pm \mathcal C
=
\Pi_\pm \mathcal C
=
\mathcal C_\pm.\qquad\qquad\]
Using the preceding identities, we obtain
\[
\begin{aligned}
\widehat U
&=
(\mathcal G_+ +\mathcal G_-)(\mathcal C_++\mathcal C_-)
\\
&=
\mathcal G_+\mathcal C_+
+
\mathcal G_-\mathcal C_- =\widehat U_+ + \widehat U_-.
\end{aligned}
\]

\smallskip
\noindent
\textbf{2. Elimination of the growing part.}

The decomposition obtained above gives 
\[ \mathcal W=\mathcal W_+ + \mathcal W_-, \qquad \mathcal W_\pm=\mathscr G_\pm \mathcal C_\pm.\] 
Here \(\,\mathcal W_+\,\) is composed of the modes corresponding to the roots with nonnegative imaginary parts and therefore grows at most polynomially in \(\,x_n,\,\) whereas \(\,\mathcal W_-\,\) corresponds to the roots with negative imaginary parts and is exponentially growing.

\noindent The assumption of the theorem is \(\,\mathcal W
    \in
    \mathscr S'(\R^{n-1}\times\overline{\R_+})^{mt}\big|_{\Omega_0\times\overline{\R_+}}.\,\)
    
\noindent We first show that the component \(\,\mathcal W_{+}\,\) is tempered. Then \(\,\mathcal W_- = \mathcal W-\mathcal W_{+}\,\) should also be tempered.

\noindent Let \(\,\chi\in \Cont^\infty_0(\Omega_0).\,\) Since \(\,\chi\,\) is smooth and compactly supported in \(\,\Omega_0\,\) and depends only on \(\,\xi',\,\) multiplication by \(\,\chi\,\) preserves temperedness.
Consequently,
\[  \chi\mathcal W
    \in
    \mathscr S'(\mathbb R^{n-1}\times\overline{\R_+})^{mt}.\]
Moreover, we can write
\[  \chi\mathcal W =
    \chi\mathscr G_{+}\mathcal C_+
    +
    \chi\mathscr G_-\mathcal C_- =
    \mathscr G_{+}(\chi \mathcal C_+)
    +
    \mathscr G_-(\chi \mathcal C_-).\]
Thus, for the localised solution, the coefficient distributions may be
replaced by
\[    \mathcal C_\pm^\chi:=\chi \mathcal C_\pm.\]
They satisfy \(\, \mathcal C_\pm^\chi\in\mathscr E'(\Omega_0)^{mt},
    \;\;
    \operatorname{supp} \,\mathcal C_\pm^\chi
    \subseteq\operatorname{supp} \,\chi.\,\)

We now prove that
\[    \mathscr G_{+}\mathcal C_+^\chi
    \in
    \mathscr S'(\mathbb R^{n-1}\times\overline{\R_+})^{mt}.\]
The matrix \(\,\mathscr G_{+}\,\) is smooth on \(\,\Omega_0\times\overline{\R_+}.\,\) By the residue formula, its entries are locally finite sums of terms associated with the roots enclosed by \(\,\Gamma_{+}.\,\) For a root \(\,\lambda_j\,\) of multiplicity \(\,q,\,\) the corresponding terms have the form
\[    p(\xi',x_n)e^{i\lambda_j(\xi')x_n},\]
where \(\,p(\xi',\cdot)\,\) is a polynomial in \(\,x_n\,\) of degree at most \(\,q-1.\,\) Since every root \(\,\lambda_j\,\) enclosed by \(\,\Gamma_{+}\,\) satisfies \(\,\operatorname{Im}\lambda_j\geq0,\,\) one has
\[    \left|e^{i\lambda_j x_n}\right|
    =
    e^{-x_n\operatorname{Im}\lambda_j}
    \leq1,
    \qquad x_n\geq0.\]
Therefore \(\,\mathscr G_{+},\,\) together with all of its derivatives, grows at most polynomially in \(\,x_n,\,\) locally uniformly in \(\,\xi'.\,\)

\noindent More precisely, for \(\,\xi' \in \operatorname{supp} \,\mathcal C_+^\chi,\,\) every multi-index \(\,\beta,\,\) and every \(\,k\in\mathbb Z_{+},\,\) there exist constants \(\,M_{\beta,k,K}\geq0,\,\) \(\,N_{\beta,k,K}\geq0\,\) such that
\[    \sup_{\xi'\in K}
    \left|
        \partial_{\xi'}^\beta
        \partial_{x_n}^k
        \mathscr G_{+}(\xi',x_n)
    \right|
    \leq
    M_{\beta,k,K}(1+x_n)^{N_{\beta,k,K}},
    \qquad x_n\geq0.\]
In particular, the restriction of \(\,\mathscr G_{+}\,\) to \(\,\operatorname{supp} \,\mathcal C_+^\chi\times\overline{\R_+}\,\) is a smooth matrix-valued function whose derivatives grow at most polynomially.

\noindent Since \(\, \mathcal C_\pm^\chi\in\mathscr E'(\Omega_0)^{mt},\,\) we have 
\(\, \mathscr G_{+}\mathcal C_+^\chi
    \in
    \mathscr S'(\mathbb R^{n-1}\times\overline{\R_+})^{mt}.\,\)

\noindent It follows that 
\[\quad \mathscr G_-\mathcal C_-^\chi
    =
    \chi\mathcal W-\mathscr G_{+}\mathcal C_+^\chi\quad\] 
should belong to \(\,\mathscr S'(\mathbb R^{n-1}\times\overline{\R_+})^{mt}.\,\)

\noindent We shall show that a component composed of the modes corresponding to the roots with negative imaginary parts of \(\,\mathscr G_-(\chi \mathcal C_-)\,\) cannot be tempered unless its coefficient distribution vanishes.

\noindent By the semigroup property and the identity \(\,\mathscr G_-(\xi',0)=\Pi_-(\xi'),\,\)
\[
\mathscr G_-(\xi',x_n)\mathscr G_-(\xi',-x_n)
=
\mathscr G_-(\xi',-x_n)\mathscr G_-(\xi',x_n)
=
\Pi_-(\xi').
\]
Thus, on \(\,\operatorname{Ran}\Pi_-(\xi'),\,\) the matrices \(\,\mathscr G_-(\xi',x_n)\,\) and \(\,\mathscr G_-(\xi',-x_n)\,\) are mutually inverse.
Consequently, locally uniformly in \(\,\xi',\,\) there exists \(\,M>0\,\) such that
\[\|\mathscr G_-(\xi',-x_n)\|
\le
Me^{-\delta x_n},
\qquad x_n\ge0 ,\]
where \(\,\|\|\,\) is a matrix norm. The same estimate holds for all derivatives of \(\,\mathscr G_-(\xi',-x_n)\,\) in \(\,\xi'.\) Assume, to the contrary, that
\[    \chi \mathcal W_-
    =
    \mathscr G_-(\mathcal C_-^\chi\otimes 1)
    \in
    \mathscr S'
    \bigl(
        \mathbb R^{n-1}\times\overline{\R_+}
    \bigr)^{mt}.\]

\noindent Since \(\,\operatorname{supp} \, \mathcal C_-^\chi\,\) is compact, there exists \(\,\delta>0\,\) such that \(\,\operatorname{Im}\lambda\leq-\delta\,\) for all roots corresponding to \(\,\mathscr G_-\,\) and all \(\,\xi'\,\) in a neighbourhood of \(\,\operatorname{supp} \,\mathcal C_-^\chi.\,\) It follows from the contour representation that \(\,\mathscr G_-(\xi',-x_n),\,\) together with all its derivatives in \(\,\xi',\,\) tends to \(\,0\,\) exponentially as \(\,x_n\to+\infty,\,\) uniformly on this neighbourhood.

\noindent Let now \(\,\psi\in C_0^\infty(\mathbb R_-)\,\) satisfy \(\,\int_{-\infty}^0 \psi(y_n)\,dy_n =1.\,\)

\noindent By the semigroup identity and the relation\(\,\Pi_-\mathcal C_-^\chi=\mathcal C_-^\chi,\,\) we have
\[    \mathcal C_-^\chi
    =
    \Pi_-\mathcal C_-^\chi
    =
    \mathscr G_-(\cdot,-x_n)
    \mathscr G_-(\cdot,x_n)\mathcal C_-^\chi
    \\
    =
    \mathscr G_-(\cdot,-x_n) \chi \mathcal W_-(\cdot,x_n).\]
For every \(\,\eta\in C_0^\infty(\Omega_0)^{mt}\,\) and every \(\,x_n\ge 0,\,\) we therefore have
\begin{align*}
\langle C_-^\chi,\eta\rangle
&=
\Big\langle
C_-^\chi\otimes 1(y_n),
\,\eta(\xi')\psi(x_n-y_n)
\Big\rangle 
\\&=
\Big\langle
\chi \mathcal W_-(\xi',y_n),
\mathscr G_-(\xi',-y_n)^*
\eta(\xi')\psi(x_n-y_n)
\Big\rangle .
\end{align*}
By assumption, \(\,\chi\mathcal W_- \in \mathscr S' \bigl(\mathbb R^{n-1}\times\overline{\mathbb R}_+\bigr)^{mt},\,\) consequently, there exist \(\,C>0\,\) and \(\,N\in\mathbb N\,\) such that
\[\bigl|
 \langle \chi\mathcal W_-,\varphi\rangle
\bigr|
\leq
C
\sum_{|\beta|+k\leq N}
\sup_{\substack{\xi'\in\mathbb R^{n-1}\\ y_n\geq0}}
(1+|\xi'|+y_n)^N
\bigl|
 \partial_{\xi'}^\beta\partial_{y_n}^k
 \varphi(\xi',y_n)
\bigr|\]
for every \(\,\varphi\in \mathscr S \bigl(\mathbb R^{n-1}\times\overline{\mathbb R}_+\bigr)^{mt}.\,\) 

\noindent Apply this estimate to
\[\varphi_{x_n}(\xi',y_n)
  :=
\mathscr G_-(\xi',-y_n)^*
\eta(\xi')\psi(x_n-y_n).\]
Let \(\,\operatorname{supp} \,\psi\subset[-b,-a]\,\) for some \(\,0<a<b.\,\) On \(\,\operatorname{supp} \,_{y_n} \psi(x_n-y_n)\,\) one then has
\[x_n+a < y_n < x_n+b.\]
Since 
\[\qquad\operatorname{supp} \,_{(\xi',\,y_n)}\varphi_{x_n}
 \subset K \times (x_n+a,x_n+b):=\operatorname{supp} \,\eta \times (x_n+a,x_n+b)\qquad\]
for every \(\,x_n\geq0,\,\) and \(\,K\,\) is compact, the factor involving \(\,\lvert\xi'\rvert\,\) can be absorbed into the constant, thus
\[\bigl|\langle C_-^\chi,\eta\rangle\bigr|
\leq
C_K
\sum_{|\beta|+k\leq N}
\sup_{\substack{\xi'\in K\\x_n+a \le y_n\\ \le x_n+b}}
(1+y_n)^N
\left|
 \partial_{\xi'}^\beta\partial_{y_n}^k
 \left(
   \mathscr G_-(\xi',-y_n)^*
   \eta(\xi')\psi(x_n-y_n)
 \right)
\right|.\]
The contour representation and the spectral separation established above imply that, for every multi-index \(\,\beta\,\) and every \(\,j\in\mathbb N_0,\,\)
\[\sup_{\xi'\in K}
\left|
 \partial_{\xi'}^\beta\partial_{y_n}^j
 \mathscr G_-(\xi',-y_n)
\right|
\leq
C_{\beta,j}e^{-\delta y_n},
\qquad y_n\geq0.\]
After applying the Leibniz rule, each term on the right-hand side is therefore bounded by
\[C_{\beta,k,\eta,\psi}
\sup_{x_n+a\leq y_n\leq x_n+b}
(1+y_n)^N e^{-\delta y_n} = C_{\beta,k,\eta,\psi}
\sup_{a\leq y_n\leq b}
(1+x_n+y_n)^N e^{-\delta y_n} e^{-\delta x_n}.\]
Hence
\[\sup_{\substack{\xi'\in K\\y_n\geq0}}
(1+y_n)^N
\left|
 \partial_{\xi'}^\beta\partial_{y_n}^k
 \varphi_{x_n}(\xi',y_n)
\right|
\longrightarrow0
\qquad\text{as } \,x_n\longrightarrow+\infty\]
for every \(\,\beta\,\) and \(\,k.\,\) It follows that
\[\bigl|\langle C_-^\chi,\eta\rangle\bigr|
\longrightarrow0
\qquad\text{as } \,x_n\longrightarrow+\infty.\]
Since the left-hand side is independent of \(\,x_n,\,\) we conclude that
\[\langle C_-^\chi,\eta\rangle=0\]
for every \(\,\eta\in C_0^\infty(\Omega_0)^{mt}.\,\) Therefore \(\,C_-^\chi=0.\,\)
Since the cut-off function \(\,\chi\,\) is arbitrary, this yields
\[C_-=0 \text{ in } \,\Omega_0,
\qquad\text{and consequently}\qquad
\mathcal W_-=0\, \text{ in } \,\Omega_0.\]

\bigskip
\textbf{3. Using the boundary condition.}
It follows that the solution has the form \(\,\widehat U = \widehat U_+.\,\) We can represent it through the fundamental solution matrix as
\[
\widehat U_+(\xi',x_n)
=
\mathcal G_+(\xi',x_n)\mathcal C_+(\xi').
\]

By Remark \ref{remark:smooth}, the required boundary traces are well defined. Since \(\,\widehat U = \widehat U_+\,\) satisfies the boundary condition, we have
\[
\left.
\mathcal B(\xi',D_n)
\widehat U_+(\xi',x_n)
\right|_{x_n=0}
=0,
\]

\noindent therefore, we obtain
\begin{multline*}
\left.
\mathcal B(\xi',D_n)
\mathcal G_+(\xi',x_n)
\right|_{x_n=0}
\mathcal C_+(\xi')
=
\\=\left(
\frac{1}{2\pi i}
\int_{\Gamma_+}
\mathcal B(\xi',\lambda)
\mathcal L(\xi',\lambda)^{-1}
\mathcal H(\xi',\lambda)\,d\lambda
\right)
\mathcal C_+(\xi') = \M(\xi')\mathcal C_+(\xi') = 0.
\end{multline*}
By the Shapiro--Lopatinskii condition, \(\,\M\,\) has \(\,\mu\,\) rows and \(\,\operatorname{rank}\M(\xi')=\mu\,\) in \(\,\Omega_0.\,\) Moreover,
\[
\M(\xi')\Pi_+(\xi')=\M(\xi'),
\qquad
\operatorname{rank}\Pi_+(\xi')=\mu.
\]
Consequently, there exists a unique left inverse on \(\,\operatorname{Ran}\Pi_+,\,\) i.e. an \(\,mt \times\mu\,\) matrix \(\,\M_\Pi\,\) such that \(\,\M_\Pi \M = \Pi_+,\,\) namely
\[
\M_\Pi(\xi') = \Pi_+ \M^* (\M \M^*)^{-1}(\xi').
\]
In this formula, the matrix \(\,\M \M^*\,\) has rank \(\,\mu\,\) in \(\,\Omega_0,\,\) and hence nonzero determinant. 

To see that the presented matrix is a unique solution of the matrix equation \(\,\M_\Pi \M = \Pi_+,\,\) note that \(\,\M\,\) is a \(\,\mu \times mt\,\) matrix with \(\,\operatorname{rank}\M(\xi')=\mu\,\) and notice the identities
\[(\M_\Pi \M)^2 = \M_\Pi \M,\quad\Pi_+^2 = \Pi_+,\]
\[\Pi_+(\M_\Pi \M) = (\M_\Pi \M)\Pi_+ = \M_\Pi \M,\]
which imply the identity
\[(\Pi_+ - \M_\Pi \M)^2 = \Pi_+ -\M_\Pi \M.\]
It follows that the ranks of matrices \(\,\Pi_+,\; \M_\Pi \M,\; \Pi_+ - \M_\Pi \M\,\) coincide with their corresponding traces, and we can see that
\[\operatorname{rank} (\Pi_+ - \M_\Pi \M) = \operatorname{tr} (\Pi_+ - \M_\Pi \M) = \operatorname{tr} (\Pi_+) -\operatorname{tr}(\M_\Pi \M) = 0.\]
But then we see that 
\[\M(\xi')\mathcal C_+(\xi') = 0 \Rightarrow \M_\Pi(\xi') \M(\xi')\mathcal C_+(\xi') = \Pi_+(\xi')\mathcal C_+(\xi') = \mathcal C_+(\xi') =0,\]
and therefore \(\,\widehat U_+(\xi',x_n)
=
\mathcal G_+(\xi',x_n)\mathcal C_+(\xi') = 0.\,\)
Thus, finally,
\[\widehat U =\widehat U_+ +\widehat U_- = 0\, \text{ in } \,\Omega_0,\]
and hence
\[\operatorname{supp} \,_{\xi'}\widehat U\subseteq\mathcal U_0. \qedhere\]

\end{proof}

\bigskip

\section{Conclusion}
In this paper, we have studied the null space of homogeneous boundary value problems for systems of constant-coefficient differential operators in a half-space within the class of tempered distributions.

We constructed a fundamental solution matrix for the transformed system away from the set where the leading coefficient of the determinant in the normal variable vanishes. This construction yields a complete representation of its distributional solutions in terms of coefficient distributions that belong to the space of admissible initial data.

For operators whose characteristic roots admit the dichotomy across the real line, the solution was decomposed into components corresponding to the two factors of the characteristic polynomial. The component associated with roots in the lower half-plane grows exponentially in the positive normal direction. We proved that this component must vanish for a tempered solution. The Shapiro-Lopatinskii condition then shows that the boundary relations annihilate the remaining component. Consequently, the tangential Fourier transform of every tempered solution of the homogeneous boundary problem is supported in the union of the set where the leading normal coefficient degenerates and the set where the two characteristic factors have a common root.

When the exceptional set consists only of the origin, the support property gives a particularly explicit description: in this case, every solution is polynomial in the tangential variables, with coefficients that are tempered distributions in the normal variable.

Several questions remain open. It would be desirable to obtain a more precise representation of solutions in the exceptional set and to investigate whether analogous support theorems remain valid for variable-coefficient operators and more
general domains. Another direction is studying the set of solutions of equations with convolutional pseudo-differential operators in domains with a nonempty boundary and corresponding boundary problems.

\bigskip

\appendix
\section*{Appendix. Rank of the boundary contour integral matrix} 
\phantomsection
\label{app:appendix}
\textbf{Reduction to a single polynomial row.}

\noindent Let \(\,v\in\mathbb C^{1\times\mu}\,\) be arbitrary and put 
\[b(\lambda)=v\mathcal B(\lambda).\]
By the definition of \(\,\mathscr C',\,\) the equality 
\[v\,\mathscr C'=0\]
holds if and only if every entry of the polynomial row \(\,b(\lambda)\widetilde{\mathcal L}(\lambda)\,\) is divisible by \(\,L^+(\lambda).\,\)

\noindent Since
\[\mathcal L(\lambda)^{-1}
=
\frac{\widetilde{\mathcal  L}(\lambda)}
{L^+(\lambda)L^-(\lambda)}\]
and \(\,L^+\,\) and \(\,L^-\,\) have no common
roots, this is equivalent to the holomorphicity of
\(\,b(\lambda)\mathcal L(\lambda)^{-1}\,\) at every root of
\(\,L^+.\,\) Thus
\begin{equation}
\label{eq:rank-holomorphic-equivalence}
v\,\mathscr C'=0
\;\iff\;
b(\lambda)\mathcal L(\lambda)^{-1}\,
\text{ is holomorphic inside } \,\Gamma^+.
\end{equation}

\textbf{The implication
\(\,v\,\M=0\,\Longrightarrow \,v\,\mathscr C'=0\).}

\noindent Suppose that 
\[v\,\M=0,\]
where
\[\M=\frac{1}{2\pi i}
\int_{\Gamma^+}
\mathcal B(\lambda)\mathcal L(\lambda)^{-1}
\mathcal H(\lambda)\,d\lambda.\]
Let \(\,\mathscr G_+(x_n)\,\) denote the evolution matrix
\eqref{evolution_+} corresponding to the roots enclosed
by \(\,\Gamma^+,\,\) and let \(\,\mathcal G_+(x_n)\,\) be its first
block row \eqref{fund_+}.
By the semigroup property,
\[\mathcal G_+(x_n+y_n)
=
\mathcal G_+(x_n)\mathscr G_+(y_n).\]
Applying \(\,b(D_{x_n})\,\) to the preceding
semigroup identity, we obtain
\[b(D_{x_n})\mathcal G_+(x_n+y_n)
=
\bigl[b(D_{x_n})\mathcal G_+(x_n)\bigr]
\mathscr G_+(y_n).\]
Setting \(\,x_n=0\,\) gives
\[b(D_{y_n})\mathcal G_+(y_n)
=
\left.
b(D_{x_n})\mathcal G_+(x_n)
\right|_{x_n=0}
\mathscr G_+(y_n).\]
By the contour representation of \(\,\mathcal G_+\),
\[\left.
b(D_{x_n})\mathcal G_+(x_n)
\right|_{x_n=0}
=
\frac{1}{2\pi i}
\int_{\Gamma^+}
b(\lambda)\mathcal L(\lambda)^{-1}\mathcal H(\lambda)
\,d\lambda
=
v\,\M.
\]
Consequently,
\[b(D_{y_n})\mathcal G_+(y_n)
=
v\,\M\,\mathscr G_+(y_n)=0.\]
Thus,
\[b(D_{x_n})\mathcal G_+(x_n)=0
\qquad\text{for all } \,x_n>0.\]
Using again the contour representation of \(\,\mathcal G_+,\,\)
we obtain
\begin{equation}
\label{eq:vanishing-exponential-integral}
\frac{1}{2\pi i}
\int_{\Gamma^+}
e^{i\lambda x_n}
b(\lambda)\mathcal L(\lambda)^{-1}\mathcal H(\lambda)
\,d\lambda=0
\qquad\text{for all }x_n>0.
\end{equation}

Set
\[r(\lambda)
=b(\lambda)\mathcal L(\lambda)^{-1}\mathcal H(\lambda).\]
Differentiating \eqref{eq:vanishing-exponential-integral} \(\,k\,\) times with respect to \(\,x_n\,\)
and letting \(\,x_n\to +0,\,\) we obtain
\[\frac{1}{2\pi i}
\int_{\Gamma^+}
\lambda^k r(\lambda)\,d\lambda=0,
\qquad k=0,\ldots,\mu-1.\]
We can decompose \(\,r(\lambda)\,\) as
\[
r(\lambda)=p(\lambda)+s(\lambda),
\]
where \(\,p(\lambda)\,\) is a polynomial row vector and
\(\,s(\lambda)\,\) is a strictly proper rational row vector
whose poles are among the zeros of \(\,L^+.\,\)
Consequently,
\[
s(\lambda)=\frac{q(\lambda)}{L^+(\lambda)},
\qquad \deg q<\mu,
\]
for some polynomial row vector \(\,q(\lambda).\,\)
Since \(\,p(\lambda)\,\) is holomorphic, the moment
identities imply
\[
\frac{1}{2\pi i}\int_{\Gamma^+}
\lambda^k\frac{q(\lambda)}{L^+(\lambda)}
\,d\lambda=0,
\qquad k=0,\ldots,\mu-1.
\]
Suppose that \(\,q\not\equiv0,\,\) and let
\(\,d=\deg q<\mu.\,\) Taking \(\,k=\mu-d-1,\,\) we obtain
\[0=
\frac{1}{2\pi i}
\int_{\Gamma^+}
\frac{\lambda^{\mu-d-1}q(\lambda)}
     {L^+(\lambda)}\,d\lambda.\]
However, the rational row vector in the integrand
has the expansion
\[\frac{\lambda^{\mu-d-1}q(\lambda)}
     {L^+(\lambda)}
=
\frac{q_d}{\lambda}+O(\lambda^{-2})
\qquad (\lambda\to\infty),\]
where \(\,q_d\neq0\,\) is the leading coefficient of
\(\,q.\,\) By the residue theorem, the integral equals \(\,q_d,\,\)
a contradiction.
Consequently \(\,q\equiv0,\,\) so all principal parts
of \(\,R\,\) at the roots of \(\,L^+\,\) vanish. Thus
\[b(\lambda)\mathcal L(\lambda)^{-1}\mathcal H(\lambda)
\]
is holomorphic at every root of \(\,L^+.\,\) In particular,
\[b(\lambda)\mathcal L(\lambda)^{-1}H_0(\lambda)\]
is holomorphic at every root of \(\,L^+.\,\)
Recall that
\[H_0(\lambda)
=
\sum_{j=1}^{t}A_j\lambda^{j-1}.\]
Hence
\[\lambda H_0(\lambda)=\mathcal L(\lambda)-A_0.\]
Multiplying this identity from the left by
\(\,b(\lambda)\mathcal L(\lambda)^{-1}\) gives
\[\lambda b(\lambda)\mathcal L(\lambda)^{-1}H_0(\lambda)
=
b(\lambda)-b(\lambda)\mathcal L(\lambda)^{-1}A_0.\]
Consequently,
\begin{equation}
\label{eq:key-rank-identity}
b(\lambda)\mathcal L(\lambda)^{-1}A_0
=
b(\lambda)
-
\lambda b(\lambda)\mathcal L(\lambda)^{-1}H_0(\lambda).
\end{equation}
The right-hand side of
\eqref{eq:key-rank-identity}
is holomorphic at every root of \(\,L^+\).
Since
\[\det A_0=\det \mathcal L(0)\neq0,\]
the matrix \(\,A_0\,\) is invertible. Therefore
\(\,b(\lambda)\mathcal L(\lambda)^{-1}\,\) is holomorphic
at every root of \(\,L^+\).
By \eqref{eq:rank-holomorphic-equivalence},
we conclude that
\[v\,\mathscr C'=0.\]

\textbf{The implication
\(\,v\,\mathscr C'=0\,\Longrightarrow \,v\M=0\).}

\noindent Suppose now that
\[v\,\mathscr C'=0.\]
By \eqref{eq:rank-holomorphic-equivalence},
the rational row \(\,b(\lambda)\mathcal L(\lambda)^{-1}\) is holomorphic inside \(\Gamma^+.\,\)
Since \(H(\lambda)\) is a polynomial matrix,
the product
\[
b(\lambda)\mathcal L(\lambda)^{-1}\mathcal H(\lambda)\]
is also holomorphic inside \(\Gamma^+.\,\)
Cauchy's theorem therefore yields
\[v\,\M
=
\frac{1}{2\pi i}
\int_{\Gamma^+}
b(\lambda)\mathcal L(\lambda)^{-1}\mathcal H(\lambda)
\,d\lambda
=0.\]

\bigskip

\section*{Funding} 

Mr. J.~Badardinov is supported by the Methusalem programme of Ghent University Special Research Fund (BOF) (Grant Number 01M01021).

\bigskip

\bibliographystyle{unsrt}
\bibliography{refs}
\end{document}